\documentclass[journal,web]{ieeecolor}
\usepackage{generic}
\usepackage{cite}
\usepackage{amsmath}
\usepackage{amssymb,bm}
\usepackage{theoremref}
\usepackage{color}
\usepackage{apptools}
\usepackage{graphicx}
\usepackage{tikz}
\usepackage{booktabs}
\newtheorem{thm}{Theorem}
\newtheorem{lem}{Lemma}
\newtheorem{prop}{Proposition}

\newtheorem{defn}{Definition}
\newtheorem{asmp}{Assumption}

\newtheorem{exmp}{Example}
\newtheorem{rem}{Remark}

\DeclareBoldMathCommand{\grad}{\mathrm{grad}}
\DeclareBoldMathCommand{\hess}{\mathrm{Hess}}

\begin{document}
\title{Deadlock-Free Navigation of Unicycles in Multi-Obstacle Environments via Vision-Based Hybrid Control}
\author{Xiyuan Zhang, Mouhacine Benosman, Jorge I. Poveda,
\thanks{ 
X. Zhang and J. I. Poveda ({\tt\small jipoveda@ucsd.edu}) are with the Department of Electrical and Computer Engineering, University of California San Diego, La Jolla, CA 92093, USA. This work was supported in part by NSF under grant ECCS CAREER
2305756. Corresponding author: Jorge I. Poveda (poveda@ucsd.edu).
}
\thanks{M. Benosman is with Amazon Robotics, Boston, MA 01864, USA.}
}

\maketitle
\begin{abstract}
We study robust stabilization and navigation of unicycle robots among multiple obstacles using vision-based feedback. To prevent obstacle-induced deadlocks, we design a novel hybrid controller that combines potential fields, barrier functions, and a local angle warping mechanism applied near the obstacles to escape undesired equilibrium points. To stabilize the position of the unicycle at a particular target point, we use a constant angular speed control law, and a gradient-based hybrid controller to regulate the forward velocity of the vehicle. The framework incorporates transformer-based visual perception to estimate the robot’s position and heading. A Controller-Aware Adaptive Perception (CAP) mechanism adjusts the region searched in each camera frame according to detection reliability and the localization accuracy required by the controller. Closed-loop numerical experiments show that the proposed algorithms avoid the fixed-mode failures associated with undesired critical points under localization noise. Additional
experiments show that CAP reduces perception computation
while maintaining successful navigation across different
initial conditions, including under degraded visual conditions.
\end{abstract}


\section{INTRODUCTION}
\IEEEPARstart{N}{avigation} with obstacle avoidance interactions is a fundamental capability in autonomous systems, such as mobile robots, with applications in environmental monitoring, industrial, automation, search-and-rescue missions, etc~\cite{russell1999odour,francis2022gas,murphy2004activities,azzollini2020extremum,lilienthal2004building,lewis2021comprehensive}. A central challenge is that obstacles generally preclude the existence of globally stabilizing smooth feedback laws because the admissible space is typically not contractive~\cite{sontag1999stability,jongeneel2023topological}. Because of this reason, traditional smooth feedback laws based on barrier functions, safety filters, navigation functions~\cite{khatib1986real,koditschek1990robot}, etc., can achieve only local or, at most, almost global asymptotic stabilization with avoidance. 
%
Because of these challenges, the state-of-the-art techniques for stabilization with obstacle avoidance rely on hybrid control~\cite{sanfelice2006robust,poveda2018hybrid,casau2019hybrid,muthukumaran2019hybrid,poveda2021robust,berkane2021obstacle,sawant2023hybrid,sawant2024hybrid,casau2024robust,wang2024hybrid,cheniouni2026hybrid,marley2021synergistic,marley2024hybrid,marley2023sufficient,braun2021augmented,glotfelter2019hybrid,abdelgalil2026hybrid,zhang2025deep,zhang2026source,de2024multihyrl}. In these controllers, the algorithms switch between a family of feedback laws carefully designed to remove from the safe workspace any potential spurious equilibrium or deadlock, enabling robust obstacle avoidance beyond what a single smooth feedback law can generally achieve.  For vehicles modeled as \emph{point-mass dynamics}, different types of hybrid controllers have been introduced during the last two decades. These include approaches based on synergistic Lyapunov-based control~\cite{sanfelice2006robust,poveda2018hybrid,casau2019hybrid,muthukumaran2019hybrid,poveda2021robust}, geometric-based hybrid switching for convex~\cite{berkane2021obstacle,sawant2023hybrid} and non-convex obstacles~\cite{sawant2024hybrid},
hybrid backstepping~\cite{casau2024robust}, generalized synergistic Lyapunov functions~\cite{wang2024hybrid}, and hybrid controllers with locally optimal avoidance laws~\cite{cheniouni2026hybrid}. In most of these works, the hybrid controllers achieve global asymptotic stability properties relative to a target set, while simultaneously rendering the safe workspace forward invariant.

On the other hand, although recent work has used hybrid control to address obstacle avoidance in \emph{nonholonomic vehicles} such as unicycles, the joint problem of multi-obstacle avoidance with target position stabilization has received less attention. For instance, in~\cite{marley2021synergistic,marley2024hybrid,marley2023sufficient}, single-obstacle avoidance problems were studied in unicycles via synergistic hybrid control barrier functions to guarantee forward invariance of the safe space. A similar problem was studied in~\cite{braun2021augmented}, while~\cite{glotfelter2019hybrid} introduced a family of hybrid controllers for local collision avoidance in unicycles. Model-free single-obstacle source seeking problems for point-mass and non-holonomic vehicles were also studied in~\cite{abdelgalil2026hybrid,zhang2025deep,zhang2026source} using hybrid extremum-seeking techniques. Hybrid controllers based on reinforcement learning have been proposed in~\cite{de2024multihyrl} for nonholonomic vehicles navigating multiple obstacles, with closed-loop stability left open. Multi-agent nonholonomic systems were also studied via  hybrid control in~\cite{de2024multihyrl}.

Despite these advances, the majority of existing approaches typically assume that state feedback is directly available to implement the control law, and have also not considered the simultaneous obstacle avoidance and position stabilization problem in unicycles evolving in multi-obstacle environments. Assuming direct access to position for feedback is restrictive for autonomous platforms that increasingly rely on learned perception to estimate their state from camera or LiDAR measurements. Indeed, modern convolutional and transformer-based architectures have achieved strong performance in detection, localization, and state estimation~\cite{zhao2024detrs}, and learned perception is increasingly being integrated into closed-loop robotic systems~\cite{dean2020robust,murillo2022data,zhang2025deep,zhang2026source,de2024multihyrl}. However, replacing traditional state feedback with vision-based feedback can fundamentally change the closed-loop system, as estimation errors perturb not only the continuous feedback direction, but also obstacle-dependent quantities, safety margins, and switching conditions. In particular, to the best of our knowledge, no existing work provides a stability analysis for nonholonomic systems that avoid multiple obstacles, let alone using a dynamic perception mechanism in the feedback loop. 

Motivated by this background, in this paper we introduce a novel hybrid controller for multi-obstacle avoidance and position stabilization in planar unicycles that have access only to vision-based feedback for the purpose of navigation. Specifically, as in~\cite{murillo2022data,zhang2025deep,zhang2026source,de2024multihyrl}, we study the scenario where the vehicle receives images from an overhead camera that provides a bird’s-eye view of a limited portion of the environment. However, unlike these earlier works, the vision estimation error is not treated as pre-defined uniformly bounded perturbation, but rather as the output of a dynamic Controller-
aware Adaptive Perception (CAP) mechanism that receives frames as inputs and generates the vehicle position and heading as outputs. Moreover, unlike the single-obstacle results of~\cite{murillo2022data,zhang2025deep,zhang2026source}, the proposed approach can handle any finite number of obstacles, and leverages a novel avoidance mechanism based on potential fields, barrier functions, and a local angular warping \emph{around each obstacle}, which can always be constructed for a general class of potentials. 
By controlling the unicycle’s heading using a constant angular velocity, the proposed controller yields a two-time scale hybrid dynamical system whose position dynamics follow a \emph{switched degenerate gradient flow}. This structure allows us to analyze the system using a combination of averaging theory and invariance principles for hybrid inclusions, while characterizing conditions on the vision-based CAP mechanism under which the closed-loop system guarantees stability and safety.  In summary, the main contributions of this paper are as follows:

1) We start by introducing a novel hybrid controller for multi-obstacle avoidance and robust stabilization in \emph{point-mass vehicles}. The proposed controller combines a common target potential with obstacle-dependent barrier functions and angular warping. The barrier functions maintain clearance from obstacles, while switching among the warped potentials provides a mechanism for deadlock resolution by allowing the robot to escape obstacle-induced spurious equilibria. The main idea is that, if each undesired critical point in the space admits a rotation that lowers the potential field (a property shown to hold for a class of pseudoconvex potentials), then a sufficiently fine bank of rotation angles guarantees the existence of a uniform synergy gap suitable for hybrid control.  The properties of the controller are characterized in Theorem~\ref{thm:1}, establishing  that the closed-loop system renders the safe set forward invariant, while achieving uniform global asymptotic stability of the target location, with no Zeno behavior.

2) Next, equipped with the nominal controller designed for point-mass vehicles, we extend the design to non-holonomic vehicles by using a constant heading speed, and a heading-regulated forward speed. In this case, the resulting closed-loop position evolves according to a class of switched degenerate gradient systems~\cite{brockett2000rate,andersson2002degenerate}. Using averaging theory~\cite{wang2012analysis} and invariance principles~\cite[Ch. 8]{goebelHybridDynamical2012} for hybrid inclusions, we show that the proposed controller achieves semi-global asymptotic stability of a compact set whose position component coincides with the target position. By adjusting the angular speed, any arbitrarily large compact set of interest can be included in the basin of attraction of the system. This result is presented in Theorem~\ref{thm:2}.

3) Finally, we incorporate the CAP perception mechanism in the closed-loop system. CAP uses three detection experts with increasing spatial coverage, which search progressively larger image regions while sharing visual features extracted by a \emph{real-time detection transformer} (RT-DETR)~\cite{zhao2024detrs}. By modeling CAP as a multi-timer sample-and-hold mechanism with discrete-time position and heading corrections provided by the detection experts, we show that under a suitable tuning of its parameters and the training guarantees of the predictor, the resulting perception error does not destroy the stability properties of the hybrid controller. Moreover, we also provide conditions on the heading correction mechanism to guarantee that, under the time-scale separation, the heading prediction error remains within the admissible bounds. The main theoretical result is presented in Theorem~\ref{theorem3}. Closed-loop experiments with learned visual estimates are also presented to illustrate the performance of the controller, and also to demonstrate that, compared to other perception-based mechanisms, such as YOLOv10~\cite{wang2024yolov10}, CAP reduces the perception computation while maintaining successful obstacle avoidance and stabilization across different initial conditions, target locations, and degraded visual conditions.

The remainder of this paper is organized as follows. Section~\ref{sec:preliminaries} presents the preliminaries. Section~\ref{sec:problemstatement} introduces the problem formulation and the proposed perception mechanism. Section~\ref{sec:pointmass} presents a hybrid controller for point-mass dynamics, and Section~\ref{sec:unicycle} considers the unicycle with perception in the loop. Section~\ref{sec:experiments} presents the numerical experiments. The analysis and proofs are presented in Section~\ref{sec:analysis}, and finally Section~\ref{sec:conclusion} end with the conclusions.

\section{PRELIMINARIES AND NOTATION}
\label{sec:preliminaries}
\subsection{Notation}
We denote the set of real and nonnegative numbers by $\mathbb{R}$ and $\mathbb{R}_{\ge0}$, respectively. We use $\mathbb{N}$ to denote the set of natural numbers including $0$. Given a closed set $\mathcal{A}\subset\mathbb{R}^n$ and a vector $x\in\mathbb{R}^n$, we use $|x|_{\mathcal{A}}:=\min_{s\in\mathcal{A}}\|x-s\|_2$ to denote the distance from $x$ to $\mathcal{A}$, where $x\mapsto\|x\|_2$ denotes the standard Euclidean norm. To simplify notation, for two (or more) vectors $u,v \in \mathbb{R}^{n}$, we write $(u,v)=[u^{\top},v^{\top}]^{\top}$ to denote their concatenation. A function $\gamma:\mathbb{R}_{\ge 0} \to\mathbb{R}_{\ge0}$ is of class $\mathcal{K}$ if it is continuous, strictly increasing, and satisfies $\gamma(0)=0$. A function $\beta:\mathbb{R}_{\geq0}\times\mathbb{R}_{\geq0}\to\mathbb{R}_{\geq0}$ is of class $\mathcal{K}\mathcal{L}$ if it is nondecreasing in its first argument, nonincreasing in its second argument, $\lim_{r\to0^+}\beta(r,s)=0$ for each $s\in\mathbb{R}_{\geq0}$, and  $\lim_{s\to\infty}\beta(r,s)=0$ for each $r\in\mathbb{R}_{\geq0}$. A set-valued map $M:\mathbb{R}^n\rightrightarrows\mathbb{R}^n$ associates every point in $\mathbb{R}^n$ with a subset of $\mathbb{R}^n$. A set-valued map $M$ is outer-semicontinuous at \(x\) if given sequences $x_k\to x$, $v_k\in M(x_k)$, and $v_k\to v$, imply $v\in M(x)$. The map \(M\) is outer-semicontinuous relative to a set \(K\) if the implication holds for every \(x\in K\) and every sequence \(x_k\in K\) converging to \(x\). A set-valued map $M$ is locally bounded relative to \(C\subset\mathbb R^n\) if, for every \(x\in\mathbb R^n\), there exist \(r>0\) and \(L<\infty\) such that $\bigcup_{y\in C\cap(x+r\mathbb B)} F(y)\subseteq L\mathbb B$. The outer semicontinuous hull of a set-valued map $M$ is the map \(\overline M\) obtained by closing its graph: $\operatorname{gph}\overline M=\operatorname{cl}(\operatorname{gph}M)$. Equivalently, $\overline M(x)=
\left\{y:\ \exists\,x_k\to x,\ \exists\,y_k\to y
\text{ with }y_k\in M(x_k)\text{ for every }k\right\}$. A differentiable function \(f\) on an open convex domain \(U\subset\mathbb R^n\) is pseudoconvex if, for every \(x,y\in U\),
\[
f(y)<f(x)
\quad\Longrightarrow\quad
\nabla f(x)^\top(y-x)<0.
\]
Every differentiable convex function is pseudoconvex. For each $\theta\in\mathbb R$, we use 
\begin{equation}\label{rotationmatrix0}
R_\theta :=\left[\begin{array}{cc}\cos\theta & -\sin\theta\\\sin\theta & \cos\theta
\end{array}\right],
\end{equation}
to denote the planar rotation matrix, which satisfies  $R_{0}=R_{\theta}^\top R_{\theta}=I_2$.

\vspace{-0.2cm}
\subsection{Hybrid Dynamical Systems}
To model our algorithms and analyze their stability properties, we will use the framework of hybrid dynamical systems (HDS)~\cite{goebelHybridDynamical2012}. Such systems are modeled as
\begin{subequations}\label{eq:HDS0}
    \begin{align}
         & z\in C,~~~~~~~~\dot{z}\in F(z)\label{HDS0:flow} \\[3pt]
         & z,\in D~~~~~~~z^+\in G(z), \label{HDS0:jump}
    \end{align}
\end{subequations}
where $z\in\mathbb{R}^n$ is the state of the system, $F:\mathbb{R}^{n}\rightrightarrows\mathbb{R}^{n}$ is called the flow map, $G:\mathbb{R}^{n}\rightrightarrows\mathbb{R}^n$ is called the jump map, $C\subset\mathbb{R}^{n}$ is called the flow set, and $D\subset\mathbb{R}^{n}$ is called the jump set. To represent a HDS with the above data we use the notation $\mathcal{H}=(C,F,D,G)$.

Solutions to HDS are defined on hybrid time domains, i.e., they are parameterized by two indices: a continuous-time index $t\in\mathbb{R}_{\geq0}$, which increases continuously during flows~\eqref{HDS0:flow}, and a discrete-time index $j\in\mathbb{N}$, which increments by one at each jump~\eqref{HDS0:jump}.  A subset $E\subset\mathbb{R}_{\geq0}\times\mathbb{N}$ is called a \textsl{compact} hybrid time domain if $E=\cup_{j=0}^{J-1}([t_j,t_{j+1}],j)$ for some finite sequence of times $0=t_0\leq t_1\ldots\leq t_{J}$. The set $E\subset \mathbb{R}_{\ge0}\times \mathbb{N}$ is a hybrid time domain if $E$ is the union of compact hybrid time domains $E_j$, satisfying $E_0\subset E_1\subset E_2\ldots\subset E_j\subset \ldots$. A hybrid solution $z$ to~\eqref{eq:HDS0} is said to be maximal if it cannot be further extended. This does not necessarily imply that $\text{sup}_t\text{dom}(z)=\infty$, or that $\text{sup}_j\text{dom}(z)=\infty$, although at least one of these two conditions should hold when $z$ is complete. For further details on solutions to HDS, their connections to hybrid time domains, and models of the form~\eqref{eq:HDS0} we refer the reader to~\cite[Chapter 2]{goebelHybridDynamical2012}. 

\begin{defn}
A HDS is said to satisfy the Hybrid Basic Conditions if: 1. \(C\) and \(D\) are closed; 2. \(F\) is outer semicontinuous and locally bounded relative to \(C\), and \(F(x)\) is nonempty and convex for every \(x\in C\); 3. \(G\) is outer semicontinuous and locally bounded relative to \(D\), and \(G(x)\) is nonempty for every \(x\in D\). \hfill $\square$
\end{defn}

In this paper, we work always with systems that satisfy the hybrid basic conditions.

\vspace{-0.2cm}
\section{PROBLEM STATEMENT}
\label{sec:problemstatement}
\begin{figure}[t!]
\centering
\hspace{-0.2cm}
\includegraphics[width=0.65\columnwidth]{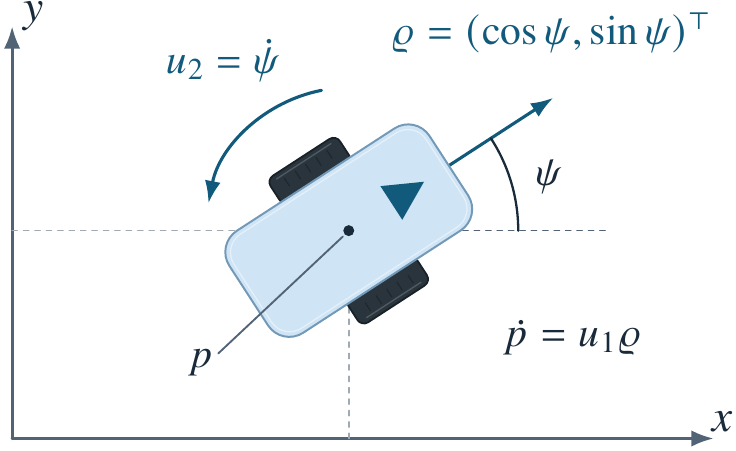}
\caption{Scheme of a unicycle with forward and backward movement. The position is denoted by $p$ and the heading by $\psi$.}
\label{fig:unicycle}
\vspace{-0.3cm}
\end{figure}

We consider a unicycle robot evolving on the plane and characterized by the following nonholonomic dynamics:
\begin{equation}
\label{eq:unicycle0}
    \dot p=u_1\varrho(\psi),
    \qquad
    \dot\psi=u_2,
    \qquad
    \varrho(\psi):=
    \begin{bmatrix}
        \cos\psi\\
        \sin\psi
    \end{bmatrix},
\end{equation}
where $p\in\mathbb{R}^2$ denotes the position and $\psi\in\mathbb{S}^1$ denotes the orientation or heading, see Figure~\ref{fig:unicycle}. The objective is to stabilize the robot at a target position \(p^\star\in\mathbb{R}^2\) while avoiding all \(N\) obstacles along the way. To achieve this goal, the controller can only use position feedback derived from images captured by a camera observing the planar workspace. Since this type of perception-based mechanism can only provide approximations of current positions and states, in addition to achieve stabilization and obstacle avoidance, the control system of the vehicle must also be robust to the approximation errors, as well as to any unavoidable small measurement noise on the sensors. As explained in the literature~\cite{sontag1999stability,jongeneel2023topological,sanfelice2006robust,poveda2018hybrid,casau2019hybrid,muthukumaran2019hybrid,poveda2021robust,berkane2021obstacle,sawant2023hybrid,sawant2024hybrid,casau2024robust,wang2024hybrid,cheniouni2026hybrid,marley2021synergistic,marley2024hybrid,marley2023sufficient,braun2021augmented,glotfelter2019hybrid,abdelgalil2026hybrid,zhang2025deep,zhang2026source,de2024multihyrl}, this type of robust stabilization problem with obstacle avoidance cannot be solved \emph{globally} by any smooth time-invariant feedback control law, even when $N=1$. Instead, to prevent obstacle-induced deadlocks and ensure robustness to position uncertainty, we design a hybrid controller that uses logic states, hysteresis, and suitable switching rules to implement different control laws depending on the current position of the vehicle.

We develop the controller for system \eqref{eq:unicycle0} in three stages,
each with its own stability result. First, in Section~\ref{sec:pointmass}, we design a hybrid controller
for the point-mass model $\dot{p}=u$ that stabilizes $p^\star$ while
avoiding all obstacles. This hybrid controller, whose stability properties are formalized in Theorem~\ref{thm:1}, forms the basis for the results that follow, and its distinguishing feature is a family of warped potentials generated from a finite set of rotation angles that facilitate the tuning and implementation of the controller. Afterwards, in Section~\ref{sec:uniA}, we design a hybrid controller for the unicycle~\eqref{eq:unicycle0} that uses exact position feedback and fast heading oscillations. Using hybrid averaging theory, we show in Theorem~\ref{thm:2} that the resulting unicycle dynamics approximate (in a closeness-of-solutions sense) the closed-loop behavior of the point-mass model, and also achieves obstacle avoidance and (practical) stability of $p^{\star}$. Finally, in Section~\ref{sec:uniB}
we incorporate a controller-aware adaptive perception mechanism based on vision transformers that
estimates the robot's position from camera images, and we show in Theorem~\ref{theorem3} that the resulting vision-based closed loop system, shown in Figure~\ref{fig:framework}, retains the practical stability
guarantee under sufficiently small perception errors and fast frame detection.
\section{A ROBUST HYBRID CONTROLLER FOR MULTI-OBSTACLE AVOIDANCE}\label{sec:pointmass}
\normalcolor
As a first step toward controlling~\eqref{eq:unicycle0}, we design a hybrid controller that stabilizes the point-mass model \(\dot{p}=u\) at the target position \(p^\star\) while avoiding all \(N\) obstacles. This system provides a reference for the design and analysis of the unicycle controller. The proposed hybrid controller is also of independent interest for point-mass systems.

\vspace{-0.2cm}
\subsection{Safe Workspace and Mechanisms for Obstacle and Deadlock Avoidance }
%
%
For the sake of simplicity of presentation, in this paper, we will focus on circular obstacles (i.e., disks). However, our approach can be extended to general convex obstacles. At the expense of some conservatism, non-circular/convex obstacles can always be embedded in inflated disks. We let $\mathcal{V}:=\{1,2,\ldots,N\}$ denote the set of obstacles, and impose the following assumption:

\vspace{0.1cm}
\begin{asmp}\label{ass:obstacle_geometry}
Each obstacle $i\in\mathcal V$ is modeled as a disk centered at $p_i\in\mathbb R^2$ with inflated radius $d_i^\star>0$. Also, for each $i\in\mathcal V$, there exist $\rho_i^{\rm off}>0$ such that the expanded disks $\mathcal O_i^{\rm off}:={p_i}+(d_i^\star+\rho_i^{\rm off})\mathbb B$ are pairwise disjoint and the target $p^\star$ lies outside their union, i.e., $p^\star\notin\bigcup_{i\in\mathcal V}\mathcal O_i^{\rm off}$. \hfill $\square$
\end{asmp}

\vspace{0.1cm}
In words, Assumption~\ref{ass:obstacle_geometry} simply states that the obstacles are embedded in disks, these disks do not intersect, and the target location $p^{\star}$ is not contained in any disk.

For each obstacle $i\in\mathcal{V}$, we define a map $s_i:\mathbb{R}^2\to\mathbb{R}$ as
\begin{equation}
\label{eq:obstacle_clearance}
    s_i(p)
    :=
    \|p-p_i\|-d_i^\star,~~~\forall~i\in\mathcal{V},
\end{equation}
which denotes the distance from the position $p\in\mathbb{R}^2$ to the obstacle $i$. We let $\underline s_i>0$ be a prescribed safety margin assign to each obstacle and we define the \emph{safe workspace} for the robot as
\begin{equation}
\label{eq:closed_safe_workspace}
    \mathcal W_{\underline s}
    :=
    \left\{
        p\in\mathbb R^2:
        s_i(p)\geq\underline s_i,
        \quad i\in\mathcal{V}
    \right\}.
\end{equation}
Since for each $p\in\mathcal W_{\underline s}$ we have that $\|p-p_i\|\geq d_i^\star+\underline s_i>0$, the function $s_i(\cdot)$ is smooth on the open neighborhood \(\mathbb R^2\setminus\{p_i\}\) of \(\mathcal W_{\underline{s}}\). To steer the robot towards $p^{\star}$, the controller will use a \emph{target potential field} $f$ that satisfies the following assumption:
%
%

\vspace{0.1cm}
\begin{asmp}\label{ass:source_field}
The function $f:\mathbb{R}^2\to\mathbb{R}$ is of class $\mathcal{C}^2$ on an open neighborhood of
$\mathcal W_{\underline s}$, and for all $p\in\operatorname{int}\mathcal W_{\underline s}$ we have that $\nabla f(p)=0\iff p=p^{\star}$. Moreover, $p^{\star}$ is the unique global minimizer of $f$ on
$\mathcal W_{\underline s}$, and $ \lim_{\|p\|\to\infty,
                    p\in\mathcal W_{\underline s}}
    f(p)
    =
    +\infty$.\hfill $\square$
\end{asmp}

\vspace{0.1cm}
\begin{rem}
The last condition in Assumption~\ref{ass:source_field} corresponds to coercivity of $f$ subject to $\mathcal{W}_{\underline{s}}$. Since $f$ is continuous and $\mathcal{W}_{\underline{s}}$ is a closed set, the assumption implies that the sub-level sets of $f$ on $\mathcal{W}_{\underline{s}}$ are compact. The use of potential functions in navigation problems is common in the literature~\cite{koditschek1990robot}, but, as noted in~\cite{sontag1999stability}, a single smooth feedback law is usually not sufficient for the purpose of robust stabilization and global obstacle avoidance. \hfill $\square$ 
\end{rem}

Using the functions $s_i$ and $f$, and to guide the robot away from the obstacles, we will use a class of navigation potentials given by
\begin{equation}\label{eq:nominal_obstacle_potential}
P_i(p):=f(p)+B_i(s_i(p)),~~\forall~i\in\mathcal{V}.
\end{equation}
which incorporates obstacle-dependent barrier functions $B_i$ that will be activated whenever the robot approximates the obstacles. To characterize these barrier functions, their activation/de-activation zones, and the deadlock avoidance mechanisms used by the controller, we introduce the following tunable parameters for each $i\in\mathcal{V}$:
\begin{equation}
\label{eq:supervisor_radii}
    0<
    \underline s_i
    <
    \rho_i
    <
    \rho_i^w
    <
    \rho_i^{\rm on}
    <
    \rho_i^{\rm off}.
\end{equation}
The roles of these parameters are described below:
\begin{figure}[t!]
\centering
\hspace{-0.2cm}
\includegraphics[width=\columnwidth]{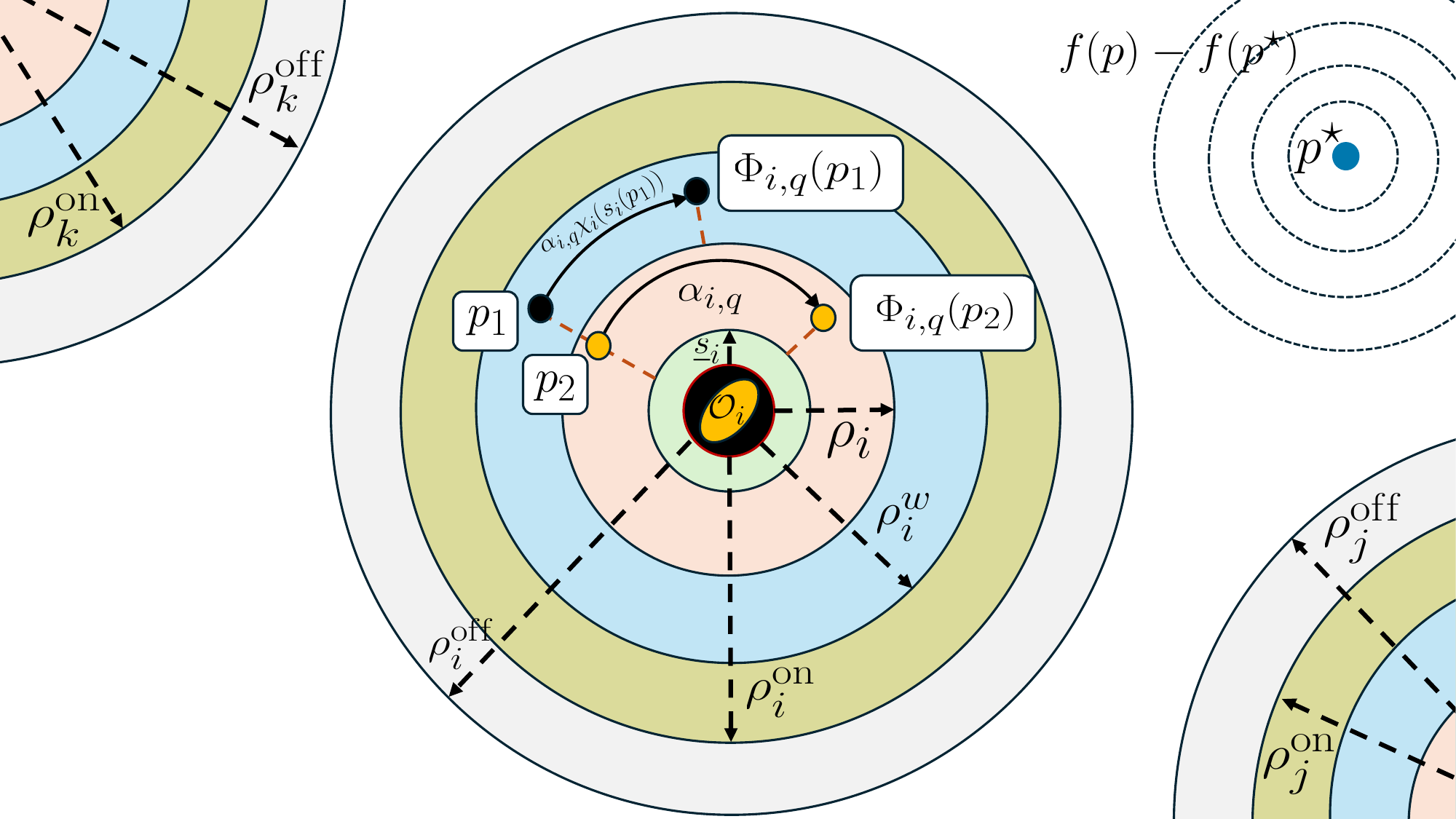}
\caption{Illustration of the role of the parameters~\eqref{eq:supervisor_radii} relative to a nominal obstacle $\mathcal{O}_i$ encapsulated by a black disk with radius $d_i^{\star}$. All the radius are exaggerate relative to the size of the obstacle only for the purpose of illustration.}
\label{fig:obs}
\vspace{-0.3cm}
\end{figure}
\vspace{0.1cm}
\noindent 
(a) The parameter $\rho_{i}^{\rm off}$, introduced in Assumption~\ref{ass:obstacle_geometry}, will be used to specify a distance from the obstacle where the avoidance mechanism can be safely de-activated by the controller. 

\noindent 
(b) On the other hand, the parameter $\rho_{i}^{\rm on}$ will specify the region where the avoidance mechanism for obstacle $i$ must be activated. The gap $\rho_{i}^{\rm off}-\rho_{i}^{\rm on}>0$ will be used to induce hysteresis and robustness margins when switching between these two modes.

\noindent 
(c)  To prevent obstacle-induced deadlocks, we will construct several (virtual) versions of the navigation potential near each obstacle. In each version, we will evaluate the potential at a point obtained by (virtually) rotating the robot’s position about the obstacle’s center. This transformation, which we call an \emph{angular warp}, is increasingly applied as the robot approaches the obstacle, and it preserves the distance to the obstacle’s boundary while modifying the direction prescribed by the feedback law. The threshold \(\rho_i^w\) defines how close the robot must be to obstacle \(i\) for this transformation to take effect. By using different rotation angles, we will obtain alternative feedback laws, allowing the controller to switch to one that commands motion from a position of current potential deadlock. The gap \(\rho_i^{\rm on}-\rho_i^w>0\) gives the controller a \emph{robustness margin} to switch into the obstacle-avoidance mode before the angular warp affects the control input, even if a small position error affects the system.

\noindent 
(d) The parameter $\rho_i$ specifies the region around the obstacle where the angular warp is fully applied and the barrier function is activated. The positive gap $\rho_i^{w}-\rho_i>0$ gives the rotation angle room to increase smoothly from zero to its full value as the robot approaches the obstacle \(i\), reaching that value at the threshold \(\rho_i\) where the barrier begins to act. Finally, the gap \(\rho_i-\underline{s}_i>0\) guarantees that the barrier begins to push the robot away from obstacle \(i\) before it reaches the minimum allowed distance \(\underline{s}_i\).

\subsection{Barrier Function Construction and Angular Warping}
For each $i\in\mathcal{V}$, we define $B_i(\cdot)$ in~\eqref{eq:nominal_obstacle_potential} as
\begin{equation}
\label{eq:polynomial_barrier}
    B_i(s)
    :=
    k_i[\rho_i-s]_+^4,
\end{equation}
where $[a]_+:=\max\{a,0\}$, and $k_i>0$ is a tunable parameter.  It is easy to see that the function $B_i$ is of class $\mathcal{C}^2$ and satisfies
\begin{equation}
\label{eq:barrier_properties}
\begin{aligned}
    B_i(s)&>0,
    &&s<\rho_i,\\
    B_i(s)&=0,
    &&s\geq\rho_i,\\
    B_i'(s)&=-4k_i(\rho_i-s)^3,
    &&s<\rho_i.
\end{aligned}
\end{equation}
In general, near the obstacle (i.e., when $s_i(p)\leq \rho_i$) the barrier $B_i$ will determine the critical points of the navigation potential $P_i$. Let 
\begin{equation}
\label{eq:obstacle_critical_set}
    \mathcal C_i
    :=
    \left\{
        c\in\mathcal W_{\underline s}:
        \underline s_i<s_i(c)<\rho_i,\;
        \nabla P_i(c)=0
    \right\},
\end{equation}
which is the set of critical points of \(P_i\) lying in the interior of the annulus around obstacle \(i\in\mathcal{V}\), with inner radius \(s_i\) and outer radius \(\rho_i\). The functions $f$ and $B_i$, and the parameters~\eqref{eq:supervisor_radii} are tuned such that the following holds:

\vspace{0.1cm}
\begin{asmp}\label{ass:critical_structure}
For each obstacle $i\in\mathcal{V}$, the set $\mathcal C_i$ is finite.
Moreover, every critical point $p'$ of $P_i$ satisfying $\underline s_i\leq s_i(p')\leq\rho_i^{\rm off}$ belongs to $\mathcal C_i$. \hfill $\square$
\end{asmp}

\vspace{0.1cm}
%
%

The deadlock-avoidance mechanism used by the controller relies on a bank of logic-mode-dependent rotation angles, defined as
\begin{equation}\label{anglesiq}
\alpha_{i,q}:=\frac{2\pi}{M_i}q,~~~~q\in\mathcal{Q}_i,
\end{equation}
where 
\begin{equation}\label{logicset}
\mathcal Q_i:=\{0,\ldots,M_i-1\},~~~M_i\in\mathbb{Z}_{\geq1}.
\end{equation}
These angles will be used to generate a family of angular warping maps near the $i^{th}$ obstacle. To define these maps, for each $i\in\mathcal{V}$, let $\chi_i:\mathbb R\to[0,1]$ be a $\mathcal{C}^2$ cutoff function satisfying
\begin{equation}
\label{eq:angular_cutoff}
    \chi_i(s)
    =
    \begin{cases}
        1,
        &s\leq\rho_i,\\
        0,
        &s\geq\rho_i^w,
    \end{cases}
\end{equation}
%
Using~\eqref{rotationmatrix0},~\eqref{eq:obstacle_clearance},~\eqref{anglesiq}, and~\eqref{eq:angular_cutoff}, let
%
\begin{equation}\label{rotationmatrix}
R_{\alpha_{i,q}\chi_i(s_i(p))}:=R_{\theta}\big|_{\theta=\alpha_{i,q}\chi_i(s_i(p))},
\end{equation}
be a logic-mode-and-position-dependent rotation matrix, which, by definition, is different from the identity only when $s_i(p)\leq\rho_i^{w}$. Using~\eqref{rotationmatrix}, we introduce the following family \emph{angular warping maps} for each obstacle $i\in\mathcal{V}$:
\begin{equation}
\label{eq:angular_warp}
    \Phi_{i,q}(p)
    :=
    p_i+
    R_{\alpha_{i,q}\chi_i(s_i(p))}
    (p-p_i),~~~q\in\mathcal{Q}_i.
\end{equation}
The following lemma states some key properties of $\Phi_{i,q}$: 

\vspace{0.1cm}
\begin{lem}\label{deformationaroundobstacles}
For each $i\in\mathcal{V}$, let $r_p=\|p-p_i\|$ and $\theta_p=\arg(p-p_i)$ denote the polar angle of \(p-p_i\), measured counterclockwise from the positive horizontal axis and taken modulo \(2\pi\). Then, $\Phi_{i,q}(\cdot)$ is a diffeomorphism on $\mathbb{R}^2\backslash\{p_i\}$, and it induces the mapping  $$(r_p,\theta_p)\mapsto\left(r_p,\,\theta_p+\alpha_{i,q}\chi_i(r_p-d_i^\star)\right).$$ In particular,
$s_i(\Phi_{i,q}(p))=s_i(p)$ for all $p\neq p_i$. \hfill $\square$
\end{lem}
%

\vspace{0.2cm}
By virtue of Lemma~\ref{deformationaroundobstacles}, the mapping $\Phi_{i,q}(\cdot)$ deforms the safe workspace only in the angular direction, i.e., every circle centered at $p_i$ is mapped onto itself. Moreover, by construction, $\Phi_{i,q}$ satisfies
\begin{equation}
\label{eq:warp_regions}
    \Phi_{i,q}(p)
    =
    \begin{cases}
        p_i+R_{\alpha_{i,q}}(p-p_i),
        & s_i(p)\leq\rho_i,\\[1mm]
        p_i+
        R_{\alpha_{i,q}\chi_i(s_i(p))}(p-p_i),
        & \rho_i<s_i(p)<\rho_i^w,\\[1mm]
        p,
        & s_i(p)\geq\rho_i^w.
    \end{cases}
\end{equation}
Thus, the full angular warping is applied only in the inner
region $s_i(p)\leq\rho_i$, and it is smoothly attenuated over the
annulus $\rho_i<s_i(p)<\rho_i^w$. Outside the warp region, $\Phi_{i,q}$ reduces to the
identity map. See the illustration in Figure~\ref{fig:obs}.

\vspace{0.1cm}
\begin{rem}
It is important to note that, for any angle $q\in\mathcal{Q}_i$ (i.e., any angle $\alpha_{i,q}$), the map $\Phi_{i,q}$ preserves safety in the workspace. Indeed, let $p\in\mathcal W_{\underline{s}}$ be a safe point in the workspace satisfying $s_i(p)\le \rho_i^{\mathrm{off}}$ for any $i\in\mathcal{V}$, so that
$p\in\mathcal O_i^{\mathrm{off}}$. Since $\Phi_{i,q}$
preserves the distance to $p_i$, we have $\underline{s}_i\le s_i(\Phi_{i,q}(p))
=s_i(p)\le \rho_i^{\mathrm{off}}$. Thus, $\Phi_{i,q}(p)$ remains in $\mathcal O_i^{\mathrm{off}}$
and satisfies the safety constraint for obstacle $i$. Also, by pairwise disjointness of the sets $\mathcal O_i^{\mathrm{off}}$, the point
$\Phi_{i,q}(p)$ lies outside $\mathcal O_\ell^{\mathrm{off}}$
for every $\ell\in\mathcal{V}$ such that $\ell\ne i$. Hence,
\begin{equation}
s_\ell(\Phi_{i,q}(p))>\rho_\ell^{\mathrm{off}}>
\underline{s}_\ell,\qquad \ell\ne i.
\end{equation}
Therefore, $\Phi_{i,q}(p)\in\mathcal W_{\underline{s}}$. \hfill $\square$
\end{rem}

\vspace{0.1cm}
\begin{exmp}
An example of a valid function $\chi_i$ satisfying~\eqref{eq:angular_cutoff} is given by
\[
\chi_i(s)=
\begin{cases}
1, & s\le \rho_i,\\[1mm]
1-10t_i(s)^3+15t_i(s)^4-6t_i(s)^5,
   & \rho_i<s<\rho_i^w,\\[1mm]
0, & s\ge \rho_i^w.
\end{cases}
\]
where $t_i(s):=(s-\rho_i)/(\rho_i^w-\rho_i)$ for all \(\rho_i<\rho_i^w\). Indeed, the interpolation polynomial \(P(t)=1-10t^3+15t^4-6t^5\) satisfies \(P(0)=1\) and \(P(1)=0\). Its first and second derivatives vanish at both endpoints, so the function is \(\mathcal{C}^2\). Moreover, \(P'(t)=-30t^2(1-t)^2<0\) for \(0<t<1\), so \(\chi_i\) decreases from \(1\) to \(0\) throughout the transition interval. \hfill $\square$
\end{exmp}

\vspace{0.1cm}
To leverage the angular warping induced by~\eqref{eq:angular_warp}, we will exploit the following assumption.

\vspace{0.1cm}
\begin{asmp}[Angular descent]\label{ass:angular_descent}
For every obstacle $i$ with center $p_i$, and every $c\in\mathcal C_i$, there exists
$\lambda_{i,c}\in\mathbb S^1$ such that
\begin{equation}
\label{eq:angular_descent}
    f\left(
        p_i+R_{\lambda_{i,c}}(c-p_i)
    \right)
    <
    f(c).
\end{equation}

\vspace{-0.4cm}
\hfill $\square$
\end{asmp}

\vspace{0.1cm}
In words, Assumption~\ref{ass:angular_descent} asks that for each critical point of $P_i$ near the obstacle, there exists a rotation angle $\lambda_{i,c}$ along which the value of $f$ decreases. Luckily, as shown in the next proposition, this property is indeed satisfied by a broad class of functions, including smooth convex functions.

\vspace{0.1cm}
\begin{prop}
\label{prop:pseudoconvex_angular_descent}
Suppose that $f$ admits a $C^1$ pseudoconvex extension to
$\mathbb R^2$ with unique global minimizer $p^\star$. Then
Assumption~\ref{ass:angular_descent} holds for every $c\in\mathcal C_i$. \hfill $\square$
\end{prop}

\vspace{0.1cm}
\begin{rem}
\label{rem:safety_synergy_compatibility}
As shown in the proof of Proposition~\ref{prop:pseudoconvex_angular_descent}, the
angular-descent property holds for every obstacle-induced critical
point independently of the barrier gain $k_i$. 
\hfill $\square$
\end{rem}

\vspace{-0.1cm}
\subsection{Warped Potentials: Safety and Synergy Gaps}
Equipped with the obstacle potential functions $P_i$ defined in~\eqref{eq:nominal_obstacle_potential} and the angular warping maps~\eqref{eq:angular_warp}, we now introduce a family of \emph{warped obstacle potential functions} for each obstacle $i\in\mathcal{V}$:
\begin{equation}
\label{eq:warped_potential}
    V_{i,q}(p):=
    P_i(\Phi_{i,q}(p))=f(\Phi_{i,q}(p))+B_i(s_i(p)),~q\in\mathcal{Q}_i,
\end{equation}
where the last equality in~\eqref{eq:warped_potential} follows from the fact that $s_i\circ\Phi_{i,q}=s_i$ (c.f., Lemma~\ref{deformationaroundobstacles}). 
Define
\begin{equation}
\label{eq:radial_source_bound}
    L_i
    :=
    \max_{\substack{p\in\mathcal W_{\underline s}\\
                    s_i(p)=\underline s_i}}
    \nabla s_i(p)^\top\nabla f(p).
\end{equation}
which is finite because the safety circle is compact.  The following lemma establishes that, for each obstacle $i\in\mathcal{V}$ there exists a gain $k_i$ in~\eqref{eq:polynomial_barrier}, such that the control law $u=-\gamma \nabla V_{i,q}(p)$, with $\gamma>0$, makes the safety boundary $s_i(p)=\underline{s}_i$ repellent.

\vspace{0.1cm}
\begin{lem}\label{lemmasafety1}
Let $\eta_i>0$ and 
\begin{equation}
\label{eq:barrier_gain_condition}
    k_i
    \geq
    \frac{[L_i]_++\eta_i}
    {4(\rho_i-\underline s_i)^3}.
\end{equation}
Then, under the gradient dynamics $\dot{p}=-\gamma \nabla V_{q,i}(p)$, we have
\begin{equation}
\dot{s}_i(p)\geq \gamma\eta_i>0
\end{equation}
for all $p\in\mathcal{W}_{\underline{s}}$ such that $s_i(p)=\underline s_i$. \hfill $\square$
\end{lem}

\vspace{0.1cm}
While the result of Lemma~\ref{lemmasafety1} guarantees forward invariance of the safety workspace under a gradient-based feedback law, it does not rule out deadlocks due to vanishing control actions at critical points of $V_{i,q}$ different from $p^{\star}$. The following lemma characterizes such critical points. The result follows by the chain-rule computation $\nabla V_{i,q}(p)
    =
    D\Phi_{i,q}(p)^\top
    \nabla P_i(\Phi_{i,q}(p))$ and the fact that $D\Phi_{i,q}(p)$ is nonsingular due to Lemma~\ref{deformationaroundobstacles}:

\vspace{0.1cm}
\begin{lem}\label{criticalpointsV}
For each $i\in\mathcal{V}$ and $q\in\mathcal{Q}_i$, we have
\begin{equation}\label{eq:critical_correspondence}
     \nabla V_{i,q}(p)=0
     \quad\Longleftrightarrow\quad
     \nabla P_i(\Phi_{i,q}(p))=0.
 \end{equation}
Therefore, every critical point of $V_{i,q}(\cdot)$ is of the form 
\begin{equation}\label{criticalpointt}
p_{q,c}:=\Phi_{i,q}^{-1}(c),~~c\in\mathcal{C}_i.
\end{equation}
where $\Phi_{i,q}$ and $\mathcal{C}_i$ are given by~\eqref{eq:obstacle_critical_set} and~\eqref{eq:angular_warp}, respectively. \hfill $\square$
\end{lem}
%
%

\vspace{0.2cm}
Having characterized the critical points of $V_{i,q}$, we next show that it is possible to escape these points by switching to a controller that implements an alternative warped obstacle potential function $V_{i,q'}$ at such points. Since the controller is agnostic to the exact location of these points, we will use the value of $V_{i,q}$ relative to a suitable threshold to indicate when such a switch must take place. Let
\begin{equation}
\label{eq:min_warped_potential}
    V_i^{\min}(p)
    :=
    \min_{q'\in\mathcal Q_i}
    V_{i,q'}(p)
\end{equation}
Since $\mathcal Q_i$ is finite and $V_{i,q}(p)$ is bounded for each $p\in\mathcal{W}_{\underline{s}}$, the minimum in~\eqref{eq:min_warped_potential} is well defined. Thus, the following \emph{obstacle synergy gap} is also well-defined for all $(p,q)\in\mathcal{W}_{\underline{s}}\times\mathcal{Q}_i$:
\begin{equation}
\label{eq:synergy_gap}
    \mu_i(p,q)
    :=
    V_{i,q}(p)-V_i^{\min}(p).
\end{equation}
The following lemma shows that, when the bank of angles~\eqref{anglesiq}-\eqref{logicset} is sufficiently large, the value of $\mu_i$ can be used as a universal flag to indicate that under the current $q^{th}$-control law, the current position can lead to deadlock:
%
%

\vspace{0.1cm}
\begin{lem}\label{lemma:synergisticgap}
Suppose that Assumption~\ref{ass:angular_descent} holds. Then, for each $i\in\mathcal{V}$, there exists $M_i\in\mathbb{Z}_{\geq1}$ sufficiently large such that  
\begin{align*}
\label{eq:uniform_synergy_gap}
    \mu_i(p_{q,c},q)
    &\geq
    \frac{1}{2}\min_{c\in\mathcal C_i}\Big(
    f(c)
    -
    \min_{\theta\in\mathbb S^1}f\left(
        p_i+R_\theta(c-p_i)
    \right)\Big)\notag\\
    &=:
    \Delta_i
    >0,
\end{align*}
for all $(q,c)\in\mathcal{Q}_i\times \mathcal{C}_i$ and each $p_{q,c}$ given by~\eqref{criticalpointt}. \hfill $\square$
\end{lem}

\vspace{0.2cm}
\begin{rem}
Since the barrier terms in~\eqref{eq:warped_potential} are independent of $q$, the result of Lemma~\ref{lemma:synergisticgap} is equivalent to
\begin{align}
    \mu_i(p_{q,c},q)
    &=
    f(c)
    -
    \min_{q'\in\mathcal Q_i}
    f\left(\Phi_{i,q'}(\Phi_{i,q}^{-1}(c))\right)\geq \Delta_i,
\end{align}
where $\Phi_{i,q'}(\Phi_{i,q}^{-1}(c))$ describes a rotation of $c$. Therefore, Lemma~\ref{lemma:synergisticgap} states that, when the $V_{i,q}$ is being evaluated at a critical point, it is possible to decrease its value at least by $\Delta_i$ using an alternative ``optimal'' warped obstacle potential function $V_{i,q'}$ with logic mode $q'$ taken from the set
\begin{equation}
\label{eq:minimizing_mode_map}
    \mathcal Q_i^\star(p)
    :=
    \arg\min_{q'\in\mathcal Q_i}V_{i,q'}(p).
\end{equation}
Note that, in general,~\eqref{eq:minimizing_mode_map} is a set-valued map. \hfill $\square$
\end{rem}
\begin{rem}
In~\cite{mayhew2010hybrid,strizic2017hybrid,abdelgalil2026hybrid}, hybrid controllers were designed using synergistic potentials constructed on the unit circle via orientation-dependent angular warps whose invertibility is ensured by a gain bound. In contrast, in our construction, each warp applies a uniform rotation to each circle centered at the active obstacle, with an angular offset that depends only on the circle’s radius and the selected bank angle. Because the warp preserves the radius, its inverse subtracts the same offset, leaving the bank angles \emph{unrestricted} by invertibility. Under the angular-descent condition~\eqref{eq:angular_descent}, this allows us to refine the angle grid~\eqref{anglesiq}-\eqref{logicset} systematically until the resulting potential family has a uniform synergy gap. 
\hfill $\square$
\end{rem}
\subsection{Hybrid Control Law and Main Result for $\mathcal{H}_1$}
Equipped with the warped potentials $V_{i,q}$ and the synergy gaps $\mu_{i}$, we can now formalize the hybrid controller for muti-obstacle avoidance and stabilization to $p^{\star}$ of the point-mass model $\dot{p}=u$. The controller makes use of a discrete mode $m\in\{0\}\cup (\mathbb{Z}_{\geq1}\times\mathbb{N})$ that satisfies
\begin{equation}
\label{eq:mode_set}
    m\in \mathcal M
    :=
    \{0\}
    \cup
    \bigcup_{i=1}^N
    \left(
        \{i\}\times\mathcal Q_i
    \right).
\end{equation}
This discrete mode will parameterize the following potential function:
\begin{equation}
\label{eq:mode_potential}
    W_m(p)
    :=
    \begin{cases}
        f(p),
        &m=0,\\[1mm]
        V_{i,q}(p),
        &m=(i,q).
    \end{cases}
\end{equation}
Let $x:=(p,m)$ denote the overall state, and define the \emph{flow map} of the system as
\begin{equation}
\label{eq:averaged_flow_map}
    \dot{x}=\begin{bmatrix}
        \dot{p}\\
        \dot{m}
    \end{bmatrix}=F(p,m)
    :=
    \begin{bmatrix}
        -\gamma\nabla W_m(p)\\
        0
    \end{bmatrix}.
\end{equation}
When $m=0$, the system will be allowed to flow via~\eqref{eq:averaged_flow_map} only when $p$ belongs to the following set
\begin{equation}
\label{eq:free_flow_set}
    C_0
    :=
    \left\{
        p\in\mathcal{W}_{\underline{s}}:
        s_i(p)\geq\rho_i^{\rm on},~~\forall~i\in\mathcal{V}\right\},
\end{equation}
which corresponds to positions whose distance \emph{to all} the obstacle's safety boundary is at least equal to $\rho_i^{\rm on}$. On the other hand, when $m=(i,q)$ for some $i\in\mathcal{V}$ and $q\in\mathcal{Q}_i$, the system will be allowed to flow via~\eqref{eq:averaged_flow_map} only when $p$ is sufficiently close to the $i^{th}$ obstacle and the synergy gap is small:
\begin{equation}
\label{eq:obstacle_flow_set}
\begin{aligned}
    C_{i,q}:=
    \big\{
        p\in\mathcal W_{\underline s}:
        &\;
        s_i(p)\leq\rho_i^{\rm off},~~\mu_i(p,q)\leq\delta_i
    \big\},
\end{aligned}
\end{equation}
where $\delta_i>0$ is a tunable parameter.
The complete \emph{flow set} of the system is then given by
\begin{equation}
C:=
(C_0\times\{0\})
\cup
\bigcup_{i=1}^N
\bigcup_{q\in\mathcal Q_i}
\left(C_{i,q}\times\{(i,q)\}\right).
\label{eq:global_flow_set}
\end{equation}
To define the jump set of the system, we consider three different types of jump-triggering conditions:

\vspace{0.1cm}\noindent 
First, when $m=0$, the system will be allowed to jump whenever the distance $p$ to \emph{at least one} obstacle $i\in\mathcal{V}$ is less than or equal to $\rho_{i}^{on}$, i.e., when $p$ belongs to the following set:
\begin{equation}
\label{eq:activation_set}
    D_{0i}
    :=
    \left\{
        p\in\mathcal{W}_{\underline{s}}:
        s_i(p)\leq\rho_i^{\rm on}
    \right\}.
\end{equation}
On the other hand, when $m=(i,q)$ for some $i\in\mathcal{V}$ and $q\in\mathcal{Q}_i$, the system will be allowed to jump either whenever $p$ is sufficiently close to the obstacle $i$ and the corresponding synergy gap is sufficiently large, i.e., when $p$ belongs to the following set:
\begin{equation}
\label{eq:synergy_jump_set}
\begin{aligned}
    D_{i,q}^{\rm syn}
    :=
    \big\{
        p\in\mathcal W_{\underline s}:
        &\;
        s_i(p)\leq\rho_i^{\rm off},~~\mu_i(p,q)\geq\delta_i
    \big\},
\end{aligned}
\end{equation}
or, whenever the position $p$ is sufficiently far away from the obstacle:
\begin{equation}
\label{eq:deactivation_set}
    D_{i,q}^{\rm off}
    :=
    \left\{
        p\in\mathcal W_{\underline s}:
        s_i(p)\geq\rho_i^{\rm off}
    \right\}.
\end{equation}
Therefore, the overall \emph{jump set} is given by
\begin{align}
D:=
\bigcup_{i=1}^N
(D_{0i}\times\{0\})\cup
\bigcup_{i=1}^N
\bigcup_{q\in\mathcal Q_i}
\left[
(D_{i,q}^{\rm syn}\cup D_{i,q}^{\rm off})
\times\{(i,q)\}
\right].
\label{eq:global_jump_set}
\end{align}
Finally, using the previously defined sets, we define the jump map of the system as follows: 

\vspace{0.1cm}\noindent 
Let $g:\mathbb{R}^2\times\mathcal{M}\rightrightarrows\mathbb{R}^2\times\mathcal{M}$ be a set-valued map that is non-empty only at points $x\in D$. Let $D^a_{i,q}:=\big(D_{0i}\times\{0\}\big)\cup \big(D_{i,q}^{\rm syn}\times\{(i,q)\}\big)$ and $D^b_{i,q}:=D_{i,q}^{\rm off}\times\{(i,q)\}$, and note that  
\begin{equation}\label{definitionsetD1}
D=\bigcup_{i=1}^N\bigcup_{q\in\mathcal{Q}_i}(D_{i,q}^a\cup D_{i,q}^b),~~~~D_{i,q}^a\cap D_{i,q}^b=\emptyset.
\end{equation}
Let  $x\in D_{i,q}^a$, for some $i\in\mathcal{V}$ and $q\in\mathcal{Q}_i$. Then
\begin{equation}
\label{eq:activation_jump}
 g(x):=
    \left\{
        (p,(i,q)):
        q\in\mathcal Q_i^\star(p)
    \right\},   
\end{equation}
which retains the same position $p$, but updates the logic mode $m$ to the current obstacle $i$ and to the optimal rotation mode $q$ corresponding to that obstacle.
%

\vspace{0.1cm}\noindent 
Let $x\in D_{i,q}^b$, for some $i\in\mathcal{V}$ and $q\in\mathcal{Q}_i$. Then,
\begin{equation}
\label{eq:deactivation_jump}
    g(x):=(p,0),
\end{equation}
which also does not change the position, but resets the logic mode to $m=0$.

\vspace{0.1cm}\noindent
The overall jump map is then given by 
\begin{equation}\label{defG1}
x^+\in G(x):=\overline{g}(x),
\end{equation}
where $\overline{g}$ is the outer-semicontinuous hull of $g$.
%
%

%

\vspace{0.1cm}
The following theorem is the first main result of this paper:

\vspace{0.1cm}
\begin{thm} \label{thm:1} 
Consider the HDS $\mathcal{H}_1$ with state $x=(p,m)$ and dynamics

\vspace{-0.4cm}
\begin{equation}\label{eq:averaged_hybrid_system}
\mathcal H_1:~~
\begin{cases}~~~
    \dot x=F(x),
    &x\in C,\\[1mm]
    ~~~x^+\in G(x),
    &x\in D,
\end{cases}
\end{equation}
and suppose that Assumptions~\ref{ass:obstacle_geometry}--%
\ref{ass:angular_descent} hold. Let $k_i$ be given by Lemma~\ref{lemmasafety1}, $M_i$ be given by Lemma~\ref{lemma:synergisticgap}, and select
\begin{equation}
\label{eq:synergy_threshold}
0<\delta_i<\Delta_i,~~~~\forall~i\in\mathcal{V}.
\end{equation}
Then, the following holds:
\begin{enumerate} \renewcommand{\labelenumi}{(\alph{enumi})}
    \item $\mathcal H_1$ satisfies the hybrid basic
    conditions;
    \item The safe workspace $\mathcal{W}_{\underline{s}}$ is forward invariant;
    \item For every initial condition in $C\cup D$ there exists a non-trivial solution, and all such (maximal) solutions are complete and non-Zeno;
    \item The compact set $\mathcal A:=\{(p^{\star},0)\}$ is UGAS, i.e., there exists $\beta_1\in\mathcal{KL}$ such that all solutions satisfy
\begin{equation}\label{KLbound}
|x(t,j)|_{\mathcal A}
\leq \beta_1\bigl(|x(0,0)|_{\mathcal A},t+j\bigr).
\end{equation}
for all $(t,j)\in\operatorname{dom}x$.  \hfill $\square$
\end{enumerate}
\end{thm}

\vspace{0.1cm}
The result of Theorem~\ref{thm:1} establishes obstacle avoidance, via the forward invariance of the safe workspace, and convergence to the target point $p^\star$ via the UGAS result of $\mathcal{A}$. Moreover, for all initial conditions the solutions are well-defined, and there is no Zeno behavior in the system. Indeed, at most two consecutive jumps can occur in each solution. Finally, since the system satisfies the hybrid basic conditions, the behavior of the system will not drastically change under the presence of small perturbations on the states and dynamics of the system~\cite[Thm.  7.21]{goebelHybridDynamical2012}. Indeed, this robustness property is key to the results in the following sections.
%
\begin{rem}[Extension to general convex obstacles]
At the cost of a more involved exposition, the angle-bank construction used by the hybrid controller can be extended to smooth convex obstacles. In particular, let \(s\) denote the distance to the obstacle and \(\vartheta\) a periodic coordinate of the nearest boundary point. In these coordinates, the warp takes the form \((s,\vartheta)\mapsto(s,\vartheta+\alpha_{i,q}\chi_i(s))\). The shift preserves distance to the obstacle and thus leaves the barrier term identical across modes. The same finite-grid argument used to establish Lemma~\ref{lemma:synergisticgap} yields a uniform synergy gap under a descent condition along the obstacle’s offset curves. Nonsmooth convex obstacles can be handled using smooth convex outer approximations. \hfill $\square$
\end{rem}
\begin{rem}
The construction of the potential~\eqref{eq:warped_potential} combines the potential-plus-barrier construction used in the hybrid controllers of~\cite{sanfelice2006robust,poveda2018hybrid,poveda2021robust}, with the space warping approach studied in the hybrid controllers of~\cite{strizic2017hybrid,mayhew2010hybrid,casau2019hybrid}. Apart from facilitating the tuning of the algorithm by allowing the angle bank to be refined for each individual obstacle, this construction preserves a prescribed nominal \emph{gradient-based} feedback away from obstacles and lets the controller compare candidate avoidance modes using only evaluations of the target potential. This approach provides a transparent and scalable architecture for the purpose of design and stability analysis, which will be particularly useful for the control of the unicycles, considered in the next section.  \hfill $\square$
\end{rem}
\section{A MULTI-OBSTACLE AVOIDANCE VISION-BASED CONTROLLER FOR UNICYCLES}
\label{sec:unicycle}
In this section, we consider the unicycle mobile robot~\eqref{eq:unicycle0}.
%
For convenience, we model the heading directly on $\mathbb{S}^1$ using the rotation matrix~\eqref{rotationmatrix} with $\theta=\frac{\pi}{2}$, and using $(p,\varrho)$ as states. Thus, we consider the dynamics:
\begin{equation}\label{unicyclepolar}
\dot{p}=u_1\varrho,~~~~~\dot \varrho=u_2R_{\frac{\pi}{2}}\varrho,\qquad (p,\varrho)\in\mathbb{R}^2 \times\mathbb S^1,
\end{equation}
where $u_1$ is the longitudinal velocity and $u_2$ is the angular velocity.
\subsection{Navigation with Ideal Position Feedback: Oscillatory Hybrid Gradient Control}
\label{sec:uniA}
To control the unicycle we consider the oscillatory hybrid gradient control law:
\begin{equation}\label{oscillatorylaw}
u_1=2\varrho^\top v_m(p),~~v_m(p)=-\gamma\nabla W_m(p),~~
u_2=\frac{\omega}{\varepsilon},
\end{equation}
where $\omega,\varepsilon>0$. Here, the angular speed is constant, and the longitudinal speed is controlled by the gradient of the potential function $W_m$ defined in~\eqref{eq:mode_potential}. 

Using $x=(p,m)$, the closed-loop system~\eqref{unicyclepolar}-\eqref{oscillatorylaw} can be written as a HDS with state $y=(x,\varrho)$ and the following dynamics:
\begin{subequations}\label{HDSH2}
\begin{align}
\dot{y}&=F_2(y):=\left(\begin{array}{c}
-2\gamma \varrho \varrho^\top\nabla W_m(p)\\
0\\
\frac{\omega}{\varepsilon}R_{\frac{\pi}{2}}\varrho
\end{array}\right),~y\in C_2:=C\times\mathbb{S}^1\label{flowmapH2}\\
y^+&\in G_2(y):=\left(\begin{array}{c}
G(x\\
\varrho
\end{array}\right),~~~~y\in D_2:=D\times\mathbb{S}^1
\end{align}
\end{subequations}
where $C$ is given by~\eqref{eq:global_flow_set}, $D$ is given by~\eqref{definitionsetD1}, and $G$ is given by~\eqref{defG1}. We refer to system~\eqref{HDSH2} as the HDS $\mathcal{H}_2$.

The closed-loop position dynamics in~\eqref{HDSH2} describe a switched \emph{degenerate gradient flow}~\cite{brockett2000rate,andersson2002degenerate} of the potential $\nabla W_{m}$. Moreover, when $\varepsilon>0$ is sufficiently small, the HDS~\eqref{HDSH2} exhibits multiple timescales in the flow map, leading to a singularly perturbed hybrid system~\cite{wang2012analysis}. In this regime, the behavior of the ``slow'' state $x$ can be approximated (up to order $\mathcal{O}(\varepsilon)$) by the trajectories of a reduced HDS obtained by \emph{averaging} the heading over one period of oscillation. This observation, combined with a LaSalle's type argument in a neighborhood of $p^{\star}$ for the original HDS $\mathcal{H}_2$, enables the following theorem, which is the second main result of this paper:
\begin{thm}\label{thm:2}
Consider the HDS $\mathcal{H}_2$ given by~\eqref{HDSH2}, and suppose that all the assumptions of Theorem~\ref{thm:1} hold. Then, there exists $\beta_2\in\mathcal{K}\mathcal{L}$ such that for each compact set $\tilde{K}\subset\mathbb{R}^2$ such that $\tilde{K}\times\mathcal{M}\subset C\cup D$, there exists $\varepsilon^\star>0$ such that for all $\varepsilon\in(0,\varepsilon^\star)$:
\begin{enumerate}\renewcommand{\labelenumi}{(\alph{enumi})}
\item $\mathcal{H}_2$ satisfies the Hybrid Basic Conditions.
\item Every solution $y$ of~\eqref{HDSH2} with $p(0,0)\in \tilde{K}$ satisfies
\[
|x(t,j)|_{\mathcal A}
\leq \beta_2\bigl(|x(0,0)|_{\mathcal A},t+j\bigr),
\]
for all $(t,j)\in\operatorname{dom}y$. 
\item All trajectories $p$ remain in the set 
\begin{equation*}
    \mathcal W_{\frac{\underline {s}}{2}}
    :=
    \left\{
        p\in\mathbb R^2:
s_i(p)\geq\frac{\underline{s}_i}{2},
        \quad i\in\mathcal{V}
    \right\}.
\end{equation*}
\end{enumerate}

\vspace{-0.4cm}
\hfill $\square$
\end{thm}
The bound of item (b) in Theorem~\ref{thm:2} establishes an asymptotic stability result for all initial positions $p$ in $K$. Since the compact set $\tilde{K}$ can be taken arbitrarily large, every initial condition of interest in the safe workspace can be embedded in this set, i.e., the stability result is of semi-global nature. Typically, satisfying item (c) for small values of \(\underline{s}_i\) and large sets \(\tilde{K}\) requires small values of \(\varepsilon\). 

\vspace{0.1cm}
\begin{rem}
It is well-known that global stabilization of the unicycle in terms of position and orientation is not possible via time-invariant smooth feedback~\cite{brockett1983asymptotic}. While hybrid controllers have been studied for the solution of this problem~\cite{hespanha1999logic}, in our setting we only address position stabilization and use a constant angular speed for the heading,  using the hybrid controller to guarantee deadlock resolution and robust obstacle avoidance. However, heading stabilization could be incorporated in our setting by switching to a position/heading stabilizing hybrid controller once the vehicle has arrived to a neighborhood of the target. Controlling the heading via constant angular speed is common in source-seeking problems~\cite{zhang2007source,abdelgalil2026hybrid}, though our approach is the first to use it in the \emph{multi-obstacle avoidance} setting.  \hfill $\square$ 
\end{rem}
\subsection{Stability with Controller-Aware Adaptive Perception}
\label{sec:uniB}
\begin{figure*}[t!]
    \centering
    \includegraphics[width=\textwidth]{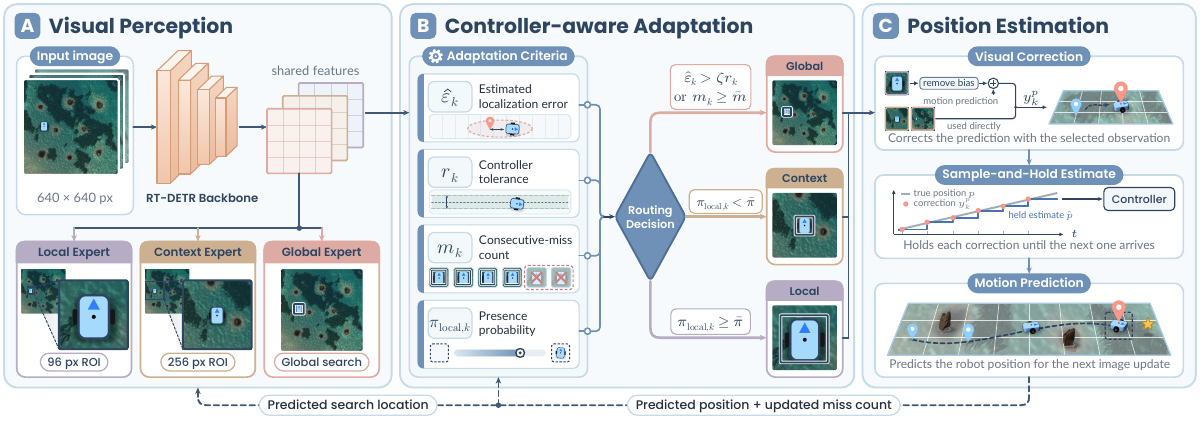}
    \caption{\textit{Controller-Aware Adaptive Perception (CAP).} \textbf{(A) Visual perception:} Three experts sharing RT-DETR features~\cite{zhao2024detrs} search progressively larger image regions, from a crop around the predicted robot position to the entire image. \textbf{(B) Controller-aware adaptation:} The expert is selected from the estimated localization error $\hat\varepsilon_k$ relative to the controller-dependent tolerance $r_k$, the number $m_k$ of consecutive misses, and the local expert's presence probability $\pi_{\mathrm{local},k}$, with tunable thresholds $\zeta\in(0,1]$, $\bar m\in\mathbb{Z}_{\geq1}$, and $\bar\pi\in(0,1)$. \textbf{(C) Position estimation:} Local observations, corrected for a heading-dependent bias, are fused with the motion prediction, i.e., the previous estimate shifted by the robot's displacement since the previous frame. Context observations within $0.15$~m of the motion prediction are also fused with this prediction, while other context observations and all global observations are used directly. The resulting correction $y_k^p$ resets $\hat p$ through~\eqref{jump1CAP}, $\hat p$ is held between accepted corrections by~\eqref{flowsCAP}, and the motion prediction centers the search regions of the next frame.}
    \label{fig:CAP}
    \vspace{-0.2cm}
\end{figure*}

\begin{figure}[t!]
\centering
\hspace{-0.2cm}
\includegraphics[width=1\columnwidth]{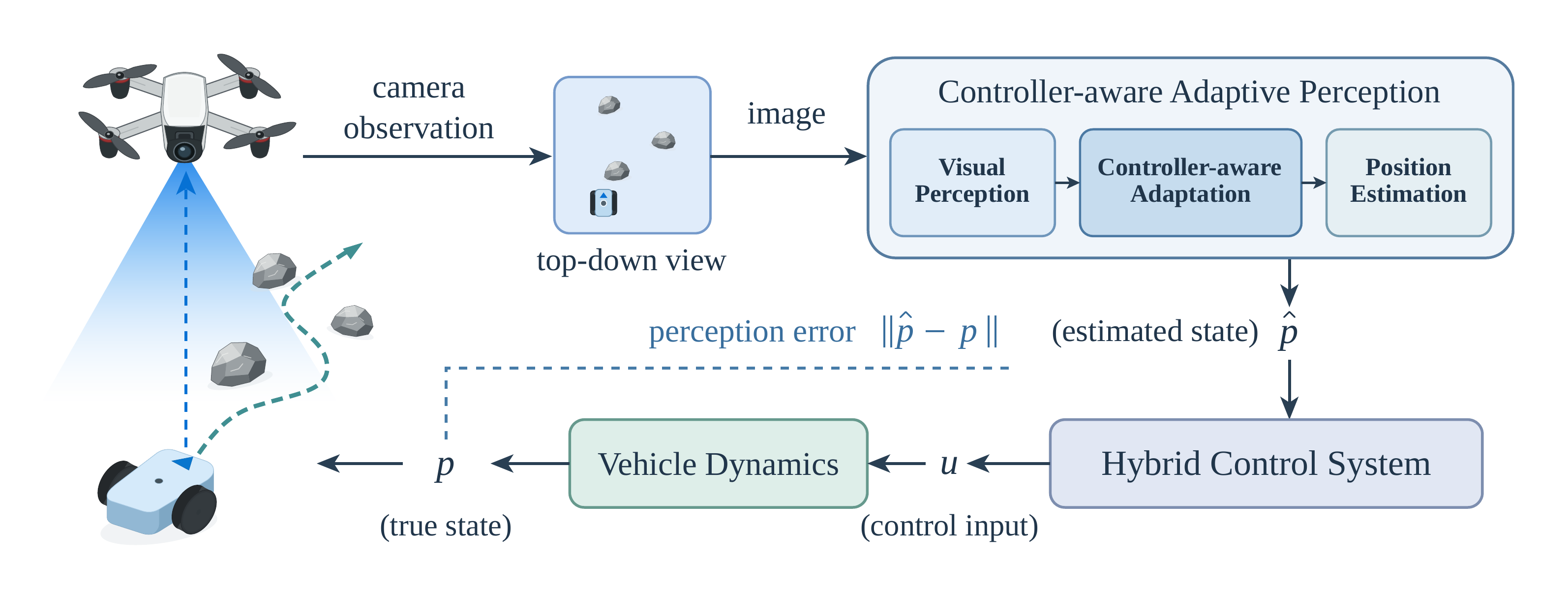}
\caption{Closed-loop perception--control interconnection for the proposed hybrid controllers. The perception mechanism processes camera observations into position estimates for the control system.}
\label{fig:framework}
\vspace{-0.3cm}
\end{figure}

Equipped with the guarantees provided by Theorem~\ref{thm:2}, in this section we consider the oscillatory control law~\eqref{oscillatorylaw} implemented using predictions $(\hat{p},\hat{\varrho})$ of the position and heading of the vehicle, generated by a vision-based perception mechanism, see Figure~\ref{fig:framework}. Specifically, we consider a Controller-Aware Adaptive Perception (CAP) mechanism that generates the estimates from camera images. We assume that CAP is being continuously supplied with frames from a camera, and uses three detection experts indexed by $\sigma\in\Sigma:=\{\mathrm{local},\mathrm{context},\mathrm{global}\}$ that search progressively larger regions in the current frame being evaluated. The local expert searches a region around the predicted robot location, the context expert searches a larger surrounding region, and the global expert searches the entire image. All three experts share visual features extracted by a Real-Time Detection Transformer (RT-DETR)~\cite{zhao2024detrs} and are trained on data separate from the closed-loop evaluation before being frozen. When processing each camera frame, CAP first looks for the robot in a small image region around its predicted position \(\hat{p}\). It can widen the search if the initial detection is uncertain or if the controller needs a more accurate position estimate. If the frame yields no usable detection, CAP keeps the predicted position. After a prescribed number $\bar m$ of consecutive frames without a usable detection, CAP searches the entire image at the next camera frame. This strategy limits the use of the more computationally expensive full-image search. 

\vspace{0.1cm}
\subsubsection{CAP Dynamics} Since CAP is being continuously supplied by frames from a camera, the dynamic component of CAP can be modeled as a sample-and-hold mechanism with two sampling clocks, one for position and another for the heading. Specifically, CAP has four internal states:
\begin{equation}\label{capstates}
\hat{y}:=(\hat p,\hat\varrho,s_p,s_h)
\in P:=\mathbb R^2\times\mathbb S^1\times[0,T_p]\times[0,T_h],
\end{equation}
where \(T_p,T_h>0\) are timer thresholds. The state $\hat{y}$ evolves continuously according to 
\begin{equation}\label{flowsCAP}
\dot{\hat p}=0,~~~~
\dot{\hat\varrho}=0,~~~
\dot s_p\in[\underline\kappa_p,\overline\kappa_p],~~~
\dot s_h\in[\underline\kappa_h,\overline\kappa_h],
\end{equation}
where $\overline{\kappa}_p\geq \underline{\kappa}_p>0$ and $\overline{\kappa}_h\geq \underline{\kappa}_h>0$ are tunable parameters. Whenever the timers satisfy $s_p=T_p$, or $s_h=T_h$, a position, or heading measurement, respectively, is accepted by CAP and incorporated into the estimates $(\hat{p},\hat{\varrho})$. In particular, when $\hat{y}\in D_{\rm cap}^1:=\{\hat{y}\in P:s_p=T_{p}\}$, CAP
supplies an accepted \emph{position} and resets the position timer $s_p$:
\begin{align}\label{jump1CAP}
\hat{y}^+=G_{\rm cap}^1(\hat{y}):=(y^p_k,\hat\varrho,0,s_h).
\end{align}
Here, \(y^p_k\in\mathbb R^2\) is the position from the \(k\)-th accepted CAP observation taken from the current frame being evaluated. When $\hat{y}\in D_{\rm cap}^2:=\{\hat{y}\in P:s_h=T_{h}\}$, CAP
supplies a \emph{heading} observation, and resets the heading timer $s_h$:
\begin{equation}\label{jump2CAP}
\hat{y}^+=G_{\rm cap}^2(\hat{y}):=(\hat p,y_k^h;s_p,0).
\end{equation}
Here, \(y^h_\ell\in\mathbb S^1\) is the \(\ell\)-th  heading accepted measurement, expressed in the same workspace frame

The set-valued nature of the model~\eqref{flowsCAP}-\eqref{jump2CAP} permits to incorporate intervals between consecutive accepted corrections that are not necessarily periodic, but simply bounded by the scalars
$T_{p}/\overline\kappa_p$ and
$T_{p}/\underline\kappa_p$ (for position), and between $T_{h}/\overline\kappa_h$ and
$T_{h}/\underline\kappa_h$ (for heading). In our model, the timers are used precisely to model these intervals, while individual camera frame processing and rejected detections remain internal to CAP. Note that the use of separate timers allow CAP to accept position and heading estimates independently, so the two estimates can be updated at different times even when they are obtained from the same camera frame. This is particularly relevant for two-time scale control laws, such as~\eqref{oscillatorylaw}.

%
%

\vspace{0.1cm}
The CAP mechanism can be modeled as the following HDS that combines the flows~\eqref{flowsCAP} and the potentially asynchronuous corrections~\eqref{jump1CAP}-\eqref{jump2CAP}:
\begin{equation}
\dot{\hat{y}}\in \{0\}\times\{0\}\times
[\underline\kappa_p,\overline\kappa_p]\times[\underline\kappa_h,\overline\kappa_h],~~~\hat{y}\in C_{\rm cap}:= P,
\end{equation}
\begin{equation}
\hat{y}^+\in G_{\rm cap}(\hat{y}):=\left\{\begin{array}{cc}
G_{\rm cap}^1(\hat{y}), &\hat{y}\in D_{\rm cap}^1\\
G_{\rm cap}^1(\hat{y})\cup G_{\rm cap}^2(\hat{y}), &\hat{y}\in D_{\rm cap}^1\cap D_{\rm cap}^2 \\
G_{\rm cap}^2(\hat{y}),&\hat{y}\in D_{\rm cap}^2\\
\end{array}\right.
\end{equation}
with jump set $D_{\rm cap}:=D_{\rm cap}^1\cup D_{\rm cap}^2$. By construction, this system satisfies the Hybrid Basic Conditions, all maximal solutions are complete, and there is no Zeno behavior.
\vspace{0.1cm}
\subsubsection{Perception-Based Closed-Loop Hybrid System}
Using the position estimates provided by the perception mechanism, the implemented control law is given by
\begin{equation}\label{controlawwperception}
u_1=2\hat{\varrho}^\top v_m(\hat{p}),~~v_m(\hat{p})=-\gamma\nabla W_m(\hat{p}),~~
u_2=\frac{\omega}{\varepsilon}.
\end{equation}
Let $e_p=\hat{p}-p$ and $e_h=\hat{\varrho}-\varrho$. Then, the closed-loop system with the perception mechanism in the loop is given by a HDS with state $(y,\hat{y})$ and data 
$$\mathcal{H}_3=(C_3,F_3,D_3,G_3),$$ where the flow set is given by $C_3:=C_2\times P$, where $C_2$ and $P$ are given by~\eqref{flowmapH2} and~\eqref{capstates}, respectively. The flow map is given by
\begin{subequations}\label{flowmap3}
\begin{align}
\dot{y}&=\left(-2\gamma \varrho (\varrho+e_h)^\top\nabla V_m(p+e_p),0,\frac{\omega}{\varepsilon}R_{\frac{\pi}{2}}\varrho\right),
\end{align}
for all $\tilde{y}:=(p+e_p,0,\varrho+e_h)\in C_2$, and
\begin{align}
\dot{\hat{y}}\in \{0\}\times\{0\}\times\left[\underline{\kappa}_p,\overline{\kappa}_p\right]\times\left[\underline{\kappa}_h,\overline{\kappa}_h\right],~~~\forall~y\in P
\end{align}
\end{subequations}
The jump map $G_3$ is given by
\begin{subequations}\label{HDSH3}
\begin{align}
G_3(y,\hat{y})=
\left\{\begin{array}{l} 
\hspace{-0.2cm}\left(\begin{array}{c}
G_2(p+e_p,m,\varrho+e_h)\\
\{\hat{y}\}
\end{array}\right),~\text{if}~(\tilde{y},\hat{y})\in D_2 \times P\vspace{0.2cm}\\
\hspace{-0.2cm}\left(\begin{array}{c}
\{y\}\\
G_{\rm cap}(\hat{y})
\end{array}\right),~\text{if}
~(\tilde{y},\hat{y})\in (C_2\cup D_2)\times D_{\rm cap}\vspace{0.2cm}\\
\hspace{-0.2cm}\left(\begin{array}{c}
G_2(p+e_p,m,\varrho+e_h)\\
\{\hat{y}\}
\end{array}
\right)\cup\left(
\begin{array}{c}
\{y\}\\
G_{\rm cap}(\hat{y})
\end{array}
\right),\\
~\text{if}~~(\tilde{y},\hat{y})\in \left(D_2\times P\right)\cap\left((C_2\cup D_2)\times D_{\rm cap}\right)
\end{array}\right.
\end{align}
\end{subequations}

\vspace{-0.3cm}\noindent 
Finally, the jump set $D_3$ is given by 
\begin{equation}
D_3:=(D_2\times P)\cup \left((C_2\cup D_2)\times D_{\rm cap}\right).
\end{equation}
In this HDS the control laws and the conditions for flows and jumps are evaluated at the perturbed state \(\tilde{y}\), which accounts for the perception error $(e_h,e_p)$. Note that these errors are precisely the type of perturbation that can drastically affect the behavior of a non-hybrid controller under the presence of obstacles or under deadlock-inducing scenarios.

The following lemma provides some sufficient conditions on CAP to obtain uniformly bounded perception errors. Since machine-learning-based prediction mechanisms are typically trained on compact sets, we restrict our analysis to such sets.

\vspace{0.1cm}
\begin{lem}\label{lem:cap_error_bound}
Let $K_{\rm cap}\subset\mathbb{R}^2$ be a compact set, and suppose that $s_h(0,0)=s_{p}(0,0)=0$, and that for every solution of $\mathcal{H}_3$ we have $\hat{p}(t,j)\in K_{\rm cap}$ for all time. Also, suppose that there exist $b_p,b_{\psi}>0$ such that the following conditions hold:
\begin{enumerate}\renewcommand{\labelenumi}{(\alph{enumi})}
\item \emph{Initizalition Condition:}
\begin{align*}
    |\hat p(0,0)-p(0,0)|&\leq b_p,~
    \operatorname{dist}_{\mathbb S^1}(\hat\varrho(0,0),\varrho(0,0))
    \leq b_\psi.
\end{align*}
where
$\operatorname{dist}_{\mathbb S^1}(\cdot)$ denotes the shortest angular distance, measured in radians.
\item \emph{Correction Condition:} If $(t,j)\in \text{dom}(y,\hat{y})$ and $(t,j+1)\in \text{dom}(y,\hat{y})$, then:
\begin{align*}
    |y_k^p-p(t,j+1)|&\leq b_p,~
    \operatorname{dist}_{\mathbb S^1}(y_k^h,\varrho(t,j+1))
    \leq b_\psi
\end{align*}
\end{enumerate}
Then, at every $(t,j)\in \text{dom}(y,\hat{y})$, we have:
\begin{subequations}\label{errorslemmabound}
\begin{align}
    \|e_p(t,j)\|
    &\leq b_p+\frac{2\gamma L_{K_{\rm cap}}T_{p}}{\underline\kappa_p},
    \label{eq:cap_position_error_bound}\\
    \operatorname{dist}_{\mathbb S^1}
       \bigl(e_h(t,j)\bigr)
    &\leq
    \min\!\left\{\pi,\,
      b_\psi+\frac{\omega T_h}
      {\varepsilon\underline\kappa_h}\right\},
    \label{eq:cap_heading_error_bound}
\end{align}
\end{subequations}
where $L_{K_{\rm cap}}>0$ . \hfill $\square$
\end{lem}
\begin{figure}[t!]
    \centering
    \includegraphics[width=0.49\textwidth]{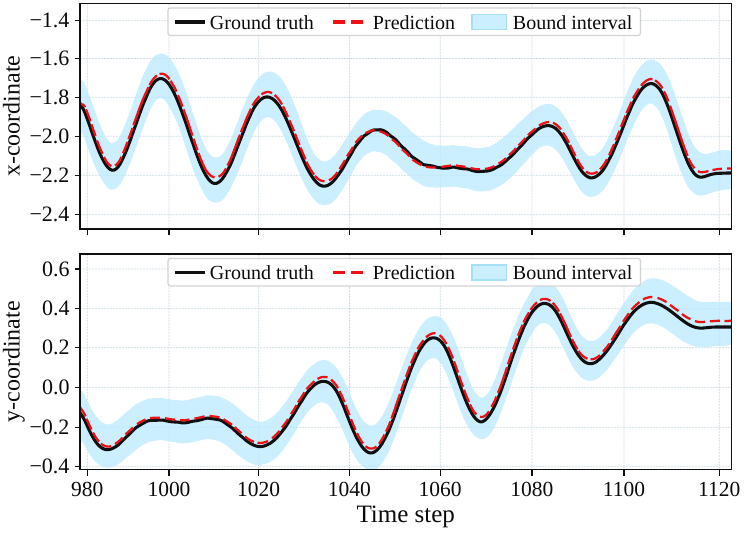}
    \caption{\small{{Comparison of estimated and ground-truth robot positions.} The $x$- and $y$-coordinates are shown over updates 980--1120 of a representative test sequence.}}
    \label{xyerror}
    \vspace{-0.5cm}
\end{figure}

\begin{rem}
The initialization condition (a) of Lemma~\ref{lem:cap_error_bound} can always be enforced a priori. Similarly, the restriction of $\hat{p}$ to the set $K_{\rm cap}$ can also be enforced via clipping and/or projections, and by taking $K_{\rm cap}$ sufficiently large to encompass every point of practical interest in the space. Since this restriction is imposed only to guarantee a uniformly bounded control input $u_1$, it can be relaxed whenever $\nabla W_m$ is uniformly bounded. On the other hand, the correction condition (b) is typically obtained via training of the Real-Time Detection Transformer (RT-DETR)~\cite{zhao2024detrs}, and it can only be verified empirically. For example, Figure~\ref{xyerror} compares the position estimates produced by CAP with the robot’s ground-truth positions over a representative segment of the test sequence, illustrating the perception error bound in~\eqref{errorslemmabound}. As observed, the CAP-generated prediction error remains within the bounds indicated by the blue-shaded region.  \hfill $\square$
\end{rem}
\begin{rem}[Perception under Fast Oscillation]
A key observation from Lemma~\ref{lem:cap_error_bound} is that, unlike~\eqref{eq:cap_position_error_bound}, the upper bound in~\eqref{eq:cap_heading_error_bound} grows as $\varepsilon\to0^+$. This is expected, as faster oscillations of the vehicle will require more frequent (i.e., smaller ratio $T_h/\underline{\kappa}_h$) heading corrections from CAP. For example, if the detection transformer can be trained to provide the correction condition of Lemma~\ref{lem:cap_error_bound} with a certain heading error $b_{\psi}$, and if the maximum allowable heading error in the HDS $\mathcal{H}_3$, under a given $\varepsilon>0$, is $e^{\rm max}_h\in\left(0,\max{\pi,b_{\psi}}\right)$, then the CAP mechanism needs to provide accepted heading measurements at least every $\frac{T_h}{\underline{\kappa}_h}$ amount of time, where
\begin{equation}
\frac{T_h}{\underline{\kappa}_h}<\frac{\varepsilon}{\omega}\left(e^{\rm max}_h-b_{\psi}\right).
\end{equation}
Thus, as the vehicle’s angular speed increases, the perception mechanism must provide valid heading corrections more frequently to maintain the same heading error bound. \hfill $\square$
\end{rem}

\vspace{0.1cm}
Equipped with Lemma~\ref{lem:cap_error_bound}, we can now present the main result of this section:

\vspace{0.1cm}
\begin{thm}\label{theorem3}
Consider the HDS $\mathcal{H}_3$ and suppose that the Assumptions of Theorem~\ref{thm:1} and Lemma ~\ref{lem:cap_error_bound} hold. Then, for each compact set $K\subset\mathbb{R}^2$ such that $K\times\mathcal{M}\subset C\cup D$, and for each $\nu>0$ sufficiently small, there exist $\varepsilon^\star>0$ such that for all $\varepsilon\in(0,\varepsilon^\star)$, there exist sufficiently small perception parameters $T_h,T_p$ and correction bounds $b_p,b_{\psi}$, such that every solution $y$ to $\mathcal{H}_3$ with $p(0,0)\in K$ satisfies
\begin{equation}\label{KLthm3}
|x(t,j)|_{\mathcal A}
\leq \beta_1\bigl(|x(0,0)|_{\mathcal A},t+j\bigr)+\nu,
\end{equation}
for all $(t,j)\in\operatorname{dom}y$. 
Moreover, all trajectories $p$ remain in the restricted safe workspace $\mathcal W_{\frac{\underline {s}}{2}}$.
\end{thm}
\begin{rem}
To the best of our knowledge, Theorem~\ref{theorem3} is the first stability result that guarantees obstacle avoidance and position stabilization for non-holonomic vehicles with perception-mechanisms in the loop. The result builds on the well-posedness of $\mathcal{H}_3$, the stability result of Theorem~\ref{thm:2} for the HDS $\mathcal{H}_2$, which, in turn, builds on the result of Theorem~\ref{thm:1} for the HDS $\mathcal{H}_1$. \hfill $\square$
\end{rem}
\section{Numerical Experiments}
\label{sec:experiments}

We illustrate the properties of the closed-loop system $\mathcal H_3$ in~\eqref{flowmap3}--\eqref{HDSH3}, focusing on deadlock avoidance, robustness to perception errors, and the interaction of control and perception.

\subsection{Simulation Setup}
\label{subsec:exp_setup}

We simulate the unicycle dynamics~\eqref{eq:unicycle0} under~\eqref{controlawwperception} using $f(p)=1.2\|p-p^\star\|^2$, $\gamma=0.025$, $u_2=\omega/\varepsilon=2\pi\cdot25$~rad/s, $d_i^\star=0.275$~m, and $(\underline s_i,\rho_i,\rho_i^w,\rho_i^{\rm on},\rho_i^{\rm off})=(0.05,0.175,0.675,0.725,0.825)$~m in~\eqref{eq:supervisor_radii} (Fig.~\ref{fig:obs}), with $k_i$ satisfying~\eqref{eq:barrier_gain_condition} at equality for $\eta_i=L_i$. For this $f$, $\mathcal C_i=\{c_i\}$, with $c_i$ behind obstacle~$i$ on the line through $p^\star$ and $p_i$. Since rotating $c_i$ by $\pi$ about $p_i$ minimizes $f$ on its circle, the two angles $\alpha_{i,q}\in\{0,\pi\}$ suffice for Lemma~\ref{lemma:synergisticgap}, and we set $\delta_i=\Delta_i/4$ in~\eqref{eq:synergy_jump_set}. We use $24$ configurations, six start--target pairs in each of four scenes with $2$, $3$, $4$, and $8$ obstacles. By default, position corrections arrive every ${T_p=20}$~ms and heading corrections every ${T_h=1}$~ms, heading errors are uniform up to ${b_\psi=2^\circ}$, and exact corrections have no position error ($b_p=0$). A trial succeeds if the robot stays within $0.125$~m of $p^\star$ for $5$~s without leaving $\mathcal W_{\underline s}$ (a safety violation) or colliding. Clearance is the distance to the boundary of $\mathcal W_{\underline s}$.

\subsection{Deadlock Avoidance and Robustness}
\label{subsec:exp_deadlock}
\label{subsec:exp_margins}

We compare the hybrid controller with two fixed controllers, the unwarped controller ($q=0$) and the controller with $q=1$. Both retain obstacle activation and deactivation but never switch the warp through~\eqref{eq:synergy_jump_set}. By~\eqref{criticalpointt}, their undesired critical points, called traps, are $c_i$ and $2p_i-c_i$, respectively. For $52$ distinct obstacle--target pairs in the scenes with $2$--$4$ obstacles, we start at both traps and $3$~mm to either side, giving $312$ initial positions. With uniformly random position errors bounded by $5$~mm, all controllers succeed. Adversarial errors of the same bound place corrections on the obstacle--target line while the robot is in $\mathcal O_i^{\rm off}$. Each fixed controller then fails near its own trap, while the hybrid controller succeeds from all $312$ positions within $600$~s, starting either with $m=0$ or in the corresponding trapped mode (Table~\ref{tab:control_results}).

At $c_i$, switching to $q=1$ lowers the potential by $\mu_i(c_i,0)=2\Delta_i>\delta_i$, enabling escape even though the gradient vanishes. With $\delta_i=2.5\Delta_i$, above this gap, all $312$ trapped-mode trials fail under the same errors. In $250$ randomized scenes with $4$--$8$ obstacles ($1252$ obstacle--target pairs), each fixed controller fails at all $2504$ starts at its trap and $3$~mm to one side. The hybrid controller reaches the target within $750$~s from all $5008$ starts near both traps, under either initialization.

\begin{table}[t]
    \caption{Deadlock avoidance and robustness to position bias.}
    \label{tab:control_results}
    \centering
    \footnotesize
    \setlength{\tabcolsep}{3pt}
    \renewcommand{\arraystretch}{1.1}
    \begin{tabular}{lcccc}
        \hline
        \multicolumn{5}{l}{
            \textit{A. Success under adversarial errors (\%)}
        }\\
        & \multicolumn{2}{c}{Fixed controller}
        & \multicolumn{2}{c}{Hybrid, initial mode}\\
        \cline{2-3}\cline{4-5}
        Initial neighborhood
        & $q=0$ & $q=1$ & $m=0$ & Trapped\\
        \hline
        $q=0$ trap & 0 & 100 & 100 & 100\\
        $q=1$ trap & 100 & 0 & 100 & 100\\
        \hline
        \multicolumn{5}{l}{
            \textit{B. Safety violations/trials under position bias}
        }\\
        & \multicolumn{2}{c}{Unwarped ($q=0$)}
        & \multicolumn{2}{c}{Hybrid}\\
        \cline{2-3}\cline{4-5}
        Bias test
        & $40$~mm & $100$~mm & $40$~mm & $100$~mm\\
        \hline
        Radial
        & 16/24 & 17/24 & 0/24 & 0/24\\
        Constant, eight directions
        & 31/192 & 78/192 & 0/192 & 0/192\\
        Radial, randomized scenes
        & 315/500 & 358/500 & 0/500 & 0/500\\
        \hline
    \end{tabular}
\end{table}

With exact position corrections, the unwarped controller passes within $26$--$36$~mm of the safety boundary in $16/24$ configurations. The hybrid controller turns around the obstacle before entering the barrier region and maintains at least $181.9$~mm clearance. We add $40$- or $100$-mm biases to every position correction, directed away from the nearest obstacle or along one of eight fixed directions $45^\circ$ apart. The radial test also includes $500$ configurations from randomized scenes, half starting directly behind an obstacle. A radial bias makes the robot appear farther from the obstacle and delays the unwarped controller's barrier-induced deflection. This controller violates the safety boundary at both bias levels and collides in some $100$-mm trials. The hybrid controller has no violations in these tests (Table~\ref{tab:control_results}) and retains at least $66$~mm clearance under the $100$-mm bias. Its median arrival time is $183.5$~s, compared with $68.1$~s for the unwarped controller, while its median path is $12\%$ longer. It spends a median $73\%$ of the travel time in mode $q=1$, where the warped gradient and the resulting speed are small.

\subsection{Vision-Based Navigation with CAP}
\label{subsec:exp_cap}

\begin{figure}[t]
    \centering
    \includegraphics[width=\columnwidth]{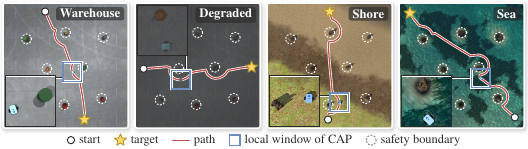}
    \caption{Four of the 15 configurations, with closer-camera insets. Degraded images are darker, blurred, and noisy (the inset enlarges the camera image); sea images show moving waves and wake.}
    \label{fig:envs}
\end{figure}

MuJoCo~\cite{todorov2012mujoco} renders the robot at its true pose in $640\times640$ overhead images of an $8\times8$~m workspace. We evaluate $15$ of the $24$ configurations in four visual environments (Fig.~\ref{fig:envs}), using experts fine-tuned with different ground textures and obstacle models. CAP searches a local $1.2$-m window around the motion prediction and calls the context expert ($3.2$-m window) when the local presence probability falls below $\bar\pi=0.5$. It calls the global expert after $\bar m=2$ consecutive misses or when the estimated localization error exceeds $\zeta r_k$, with $\zeta=0.8$. The tolerance $r_k$ in Fig.~\ref{fig:CAP} is at most half the predicted clearance over the next two frames. These settings are fixed across environments. We compare CAP with local-only and global-only perception, each running its expert at every frame.

All $180$ navigation trials ($15$ configurations, four environments, and three perception policies) succeed, with clearance at least $175.8$~mm. CAP produces the same jumps as with exact position corrections in $60/60$ trials, compared with $56/60$ for local-only and $59/60$ for global-only perception. The hybrid controller's clearance gives $r_k>75$~mm, above the correction errors of CAP and local-only perception. Global-only false detections exceed $r_k$ for one to four consecutive frames on degraded and sea images (Table~\ref{tab:perception_results}). CAP calls the global expert in $1.5\%$ of frames and the context expert only on degraded images, in $49\%$ of those frames.

\begin{table}[t]
    \caption{Vision-based navigation: maximum normalized correction error $100\max_k(\|y_k^p-p(t_k)\|/r_k)$ and mean perception time on an RTX~5080. C/L/G denote CAP/local-only/global-only.}
    \label{tab:perception_results}
    \centering
    \footnotesize
    \setlength{\tabcolsep}{4pt}
    \renewcommand{\arraystretch}{1.1}
    \begin{tabular}{lrrrrrr}
        \hline
        & \multicolumn{3}{c}{Max. normalized error (\%)}
        & \multicolumn{3}{c}{Time (ms/frame)}\\
        \cline{2-4}\cline{5-7}
        Environment & C & L & G & C & L & G\\
        \hline
        Warehouse & 11 & 19 & 7    & 1.78 & 1.64 & 9.75\\
        Degraded  & 21 & 36 & 157  & 5.92 & 1.64 & 9.75\\
        Shore     & 11 & 18 & 7    & 1.78 & 1.64 & 9.75\\
        Sea       & 16 & 23 & 3494 & 1.79 & 1.64 & 9.75\\
        \hline
    \end{tabular}
\end{table}

The accuracy requirement becomes tighter with the unwarped controller, which passes near obstacles with $r_k<25$~mm. We pool these frames over the $15$ configurations, excluding occlusions. Local-only errors exceed $r_k$ in $4\%$ of these frames on warehouse images and $35\%$ on degraded images, while CAP's errors remain below $r_k$. CAP also corrects the local expert's heading-dependent bias. On degraded images, minimum clearance is $6.7$~mm with local-only perception and $24.3$~mm with CAP. These results illustrate the effect of correction accuracy on the $b_p$ term in~\eqref{eq:cap_position_error_bound}.

In separate lost-track tests with the hybrid controller, we shift the motion prediction once by $0.8$ or $2.0$~m. CAP recovers within two frames in all $40$ trials. Global-only perception also recovers in $40/40$ trials, while local-only perception recovers in $10/40$, leaves $\mathcal W_{\underline s}$ in $14/40$, and collides in $9/40$. CAP's wider search windows allow it to recover when the robot leaves the local window.

Frequent corrections reduce the $T_p$ term in~\eqref{eq:cap_position_error_bound}. At the same average GPU budget per unit simulated time as CAP on warehouse images, global-only perception updates every approximately $110$~ms, compared with CAP's $20$~ms. At this interval, the robot oscillates without reaching the target in $10/15$ trials, even without inference delay. Exact position corrections at the same interval produce the same failure.

We test the role of $r_k$ by replacing it with a constant $78$~mm in the global-expert trigger. This value was selected beforehand to match CAP's $4.4\%$ global-call fraction with the unwarped controller on warehouse images. In frames with $r_k<25$~mm, global calls drop from $93\%$ to $4\%$, and the maximum error relative to the original $r_k$ increases from $33\%$ to $85\%$. On degraded images, the fixed-threshold variant exceeds $r_k$ in $2/15$ trials despite making $37\%$ more global calls. The adaptive tolerance concentrates global calls in frames where the controller requires more accurate localization.

\subsection{Effect of Correction Rates and Heading Errors}
\label{subsec:exp_rates}
With exact corrections, all $15$ configurations succeed at the tested heading intervals $T_h\leq10$~ms, but none succeeds at $T_h=20$~ms, when the heading rotates by $\pi$ between corrections. Increasing the uniform heading-error bound from $2^\circ$ to $30^\circ$, $60^\circ$, and $90^\circ$ increases median arrival time from $248$~s to $259$, $299$, and $388$~s; one trial at $90^\circ$ does not arrive within $600$~s. For gains up to $10\gamma$ and $T_p$ from $2$ to $200$~ms, all configurations succeed at tested values of $\gamma T_p$ up to twice the default, while only $3/15$ succeed at ten times the default. These observations illustrate the dependence of the error bounds in~\eqref{errorslemmabound} on $\gamma T_p$ and $\omega T_h/\varepsilon$.
\section{ANALYSIS AND PROOFS}\label{sec:analysis}
\vspace{0.2cm}
\noindent 
\textbf{Proof of Lemma~\ref{deformationaroundobstacles}:} Using polar coordinates, and relative to $p_i$, the position $p$ can be written  as $p=p_i+r
(\cos\theta;\sin\theta)$, $r=\|p-p_i\|>0$. Then, \(\Phi_{i,q}\) gives
\[
\Phi_{i,q}(p)
=
p_i+r
\begin{bmatrix}
\cos(\theta+\alpha_{i,q}\chi_i(s_i(p)))\\
\sin(\theta+\alpha_{i,q}\chi_i(s_i(p)))
\end{bmatrix}.
\]
Therefore, in obstacle-centered polar coordinates, the induced map is given by $ (r,\theta)
    \mapsto
    \left(
        r,\,
        \theta+
        \alpha_{i,q}\chi_i(r-d_i^\star)
    \right).$ Thus, $\Phi_{i,q}$ leaves the radial coordinate unchanged and
modifies only the angular coordinate by an amount that depends
smoothly on the radius. In particular,
\begin{equation}
\label{eq:warp_radius_preservation}
\begin{aligned}
    \|\Phi_{i,q}(p)-p_i\|=
    \left\|
        R_{\alpha_{i,q}\chi_i(s_i(p))}
        (p-p_i)
    \right\|=
    \|p-p_i\|,
\end{aligned}
\end{equation}
where we used the orthogonality of the rotation matrix.
Consequently,
\begin{equation}
\label{eq:warp_clearance_invariance}
    s_i(\Phi_{i,q}(p))
    =
    \|\Phi_{i,q}(p)-p_i\|-d_i^\star
    =
    s_i(p).
\end{equation}
Moreover, since the radial coordinate is preserved, the inverse
transformation is obtained by reversing the angular displacement:
\begin{equation}
\label{eq:angular_warp_inverse}
    \Phi_{i,q}^{-1}(z)
    =
    p_i+
    R_{-\alpha_{i,q}\chi_i(s_i(z))}
    (z-p_i).
\end{equation}
%
and therefore
\begin{align*}
    \Phi_{i,q}^{-1}(\Phi_{i,q}(p))&=
    p_i+
    R_{-\alpha_{i,q}\chi_i(s_i(\Phi_{i,q}(p)))}
    \big(\Phi_{i,q}(p)-p_i\big)\\
    &=
    p_i+
    R_{-\alpha_{i,q}\chi_i(s_i(p))}
    R_{\alpha_{i,q}\chi_i(s_i(p))}
    (p-p_i)\\
    &=p.
\end{align*}
The converse identity
$\Phi_{i,q}(\Phi_{i,q}^{-1}(z))=z$ follows analogously.
Hence, on any annular neighborhood that excludes the center
$p_i$, both $\Phi_{i,q}$ and $\Phi_{i,q}^{-1}$ are smooth, and
$\Phi_{i,q}$ is a smooth diffeomorphism.  \hfill $\blacksquare$

\vspace{0.1cm}\noindent 
\textbf{Proof of Lemma~\ref{lemmasafety1}:} Since $\chi_i=1$ in a neighborhood of
$s_i(p)=\underline s_i$, we have that $\Phi_{i,q}(p)=p_i+R_{\alpha_{i,q}}(p-p_i)$ and $D\Phi_{i,q}(p)=R_{\alpha_{i,q}}$. Therefore, on $s_i(p)=\underline s_i$, we have
\begin{align*}
\nabla s_i(p)^\top\nabla V_{i,q}(p)
&=\nabla s_i(p)^\top D\Phi_{i,q}(p)^\top
    \nabla P_i(\Phi_{i,q}(p))\\
    &=\nabla s_i(p)^\top R_{\alpha_{i,q}}^\top (\nabla f(\Phi_{i,q}(p))+\nabla B_i(s_i(p)))
    \\
    &=\nabla s_i(p)^\top R_{\alpha_{i,q}}^\top\nabla f(\Phi_{i,q}(p))\\
    &+\nabla s_i(p)^\top R_{\alpha_{i,q}}^\top\nabla \big(B_i(s_i(\Phi_{i,q}(p)))\big)
    \\
    &=\nabla s_i(p)^\top R_{\alpha_{i,q}}^\top R_{\alpha_{i,q}} \nabla f(\Phi_{i,q}(p))\\
    &-4k_i\nabla s_i(p)^\top R_{\alpha_{i,q}}^\top R_{\alpha_{i,q}}(\rho_i-s_i(p))^3\nabla s_i(p)
    \\
    &=
\nabla s_i(\Phi_{i,q}(p))^\top
\nabla f(\Phi_{i,q}(p))-4k_i(\rho_i-\underline s_i)^3
\end{align*}
where the last equality follows by the facts that $R_{\alpha_{i,q}}^\top R_{\alpha_{i,q}}=I$,  $\nabla s_i(p)^\top \nabla s_i(p)= 1$, and $\nabla(s_i\circ\Phi_{i,q})(p)
=D\Phi_{i,q}(p)^\top\nabla s_i(\Phi_{i,q}(p))
=\nabla s_i(p)$. Using~\eqref{eq:radial_source_bound}, we conclude that on $s_i(p)=\underline s_i$:
\begin{align}
\nabla s_i(p)^\top\nabla V_{i,q}(p)
&\leq
L_i
-
4k_i(\rho_i-\underline s_i)^3
\nonumber\leq-\eta_i.
\label{eq:strict_safety_margin}
\end{align}
Hence, under the obstacle-mode gradient dynamics $\dot{p}=-\gamma \nabla V_{i,q}(p)$, we get
\begin{equation}
\label{eq:safety_derivative}
    \dot s_i(p)
    =
    -\gamma
    \nabla s_i(p)^\top\nabla V_{i,q}(p)
    \geq
    \gamma\eta_i>0
\end{equation}
at the safety boundary $s_i(p)=\underline s_i$. \hfill $\blacksquare$

\vspace{0.1cm}\noindent 
\textbf{Proof of Lemma~\ref{lemma:synergisticgap}:}
For each $c\in\mathcal C_i$, define $g_{i,c}(\theta):=
    f\left(
        p_i+R_\theta(c-p_i)
    \right)$. By Assumption~\ref{ass:angular_descent}, we have
\begin{equation}
\label{eq:angular_drop}
    d_{i,c}
    :=
    f(c)
    -
    \min_{\theta\in\mathbb S^1}g_{i,c}(\theta)
    >0.
\end{equation}
Since $\mathcal C_i$ is finite, we can define
\begin{equation}
\label{eq:min_angular_drop}
    d_i
    :=
    \min_{c\in\mathcal C_i}d_{i,c}
    >0.
\end{equation}
Choose $M_i\in\mathbb N$ sufficiently large and define $\Theta_i:=\left\{\frac{2\pi k}{M_i}:
        k=0,\ldots,M_i-1\right\}$ such that
\begin{equation}
\label{eq:grid_approximation}
    \min_{\theta\in\Theta_i}g_{i,c}(\theta)
    \leq
    \min_{\theta\in\mathbb S^1}g_{i,c}(\theta)
    +
    \frac{d_i}{2}
\end{equation}
for every $c\in\mathcal C_i$. Such an $M_i$ always exist because of the joint continuity of \((c,\theta)\mapsto g_{i,c}(\theta)\) on the compact set \(\mathcal C_i\times\mathbb S^1\).  
Since the barrier term in~\eqref{eq:warped_potential} is independent of $q$,
\begin{align}
    \mu_i(p,q)
    &=
    f(\Phi_{i,q}(p))
    -
    \min_{q'\in\mathcal Q_i}
    f(\Phi_{i,q'}(p))
\label{eq:synergy_gap_measurement}
\end{align}
Let  $p_{q,c}=\Phi_{i,q}^{-1}(c)$, where $c\in\mathcal C_i$. 
By the definition of \(\Phi_{i,q}\),
\[
c
=p_i+R_{\alpha_{i,q}\chi_i(s_i(p_{q,c}))}(p_{q,c}-p_i).
\]
Since rotations preserve norms, we have that  \(\|c-p_i\|=\|p_{q,c}-p_i\|\). Since \(s_i(p)=\|p-p_i\|-d_i^\star\), by the definition of $\mathcal{C}_i$, it follows that
\[
s_i(p_{q,c})=s_i(c)\le\rho_i,
\qquad
\chi_i(s_i(p_{q,c}))=1.
\]
Therefore, \(c-p_i=R_{\alpha_{i,q}}(p_{q,c}-p_i)\). Multiplying by \(R_{-\alpha_{i,q}}\) gives $p_{q,c}-p_i=R_{-\alpha_{i,q}}(c-p_i)$, which implies that 
\begin{align}
\Phi_{i,q'}(p_{q,c})
&=p_i+R_{\alpha_{i,q'}}(p_{q,c}-p_i)\notag\\
&=p_i+R_{\alpha_{i,q'}}R_{-\alpha_{i,q}}(c-p_i)\notag\\
&=p_i+R_{\alpha_{i,q'}-\alpha_{i,q}}(c-p_i),\label{defeda}
\end{align}
where the last line uses the identify \(R_\beta R_\gamma=R_{\beta+\gamma}\).
 Therefore, using~\eqref{eq:angular_drop},~\eqref{eq:min_angular_drop}, ~\eqref{eq:grid_approximation},~\eqref{eq:synergy_gap_measurement}, and~\eqref{defeda}, we obtain the synergistic gap result. \hfill $\blacksquare$

\subsection{Proof of Theorem~\ref{thm:1}: Items (a)-(b)}
We proceed to prove each of the items in the theorem.

\vspace{0.2cm}\noindent
\subsubsection{Proof of Item (a)} The set $\mathcal W_{\underline s}$ is closed because it is a
finite intersection of closed superlevel sets of continuous
functions. Consequently, and since the functions $s_i$ and $\mu_i$ are continuous, the sets $C_0$, $D_{0i}$, $C_{i,q}$,
$D_{i,q}^{\rm syn}$, and $D_{i,q}^{\rm off}$ are closed.
Since the mode sets are finite, $C$ and $D$ are finite unions of
closed sets and are therefore closed.

To show that $F$ satisfifes the basic conditions, let \(U\) be an open neighborhood of \(\mathcal W_{\underline s}\) on which \(f\) is \(\mathcal{C}^2\). Since \(C_0\subset\mathcal W_{\underline s}\subset U\), \(W_0=f\) is \(\mathcal{C}^2\) on an open neighborhood of \(C_0\).  Also, for each mode \((i,q)\) and every \(p\in C_{i,q}\), we have
\[
\underline s_i\le s_i\bigl(\Phi_{i,q}(p)\bigr)
=s_i(p)\le\rho_i^{\rm off},
\]
which implies that
 \(\Phi_{i,q}(p)\in\mathcal O_i^{\rm off}\). Since \(\mathcal O_i^{\rm off}\cap\mathcal O_\ell^{\rm off}=\varnothing\) for every \(\ell\ne i\), it follows that
\[
s_\ell\bigl(\Phi_{i,q}(p)\bigr)>\rho_\ell^{\rm off}>\underline s_\ell
\qquad\text{for every }\ell\ne i.
\]
Therefore, \(\Phi_{i,q}(C_{i,q})\subset\mathcal W_{\underline s}\subset U\). By continuity of \(\Phi_{i,q}\), the set
\[
U_{i,q}:=\{p\in\mathbb R^2\setminus\{p_i\}:\Phi_{i,q}(p)\in U\}
\]
is an open neighborhood of \(C_{i,q}\). Since \(\Phi_{i,q}\) and \(s_i\) are \(\mathcal{C}^2\) away from \(p_i\), and \(B_i\) is \(C^2\) on \(\mathbb R\), the function \(W_{(i,q)}=f\circ\Phi_{i,q}+B_i\circ s_i\) is \(\mathcal{C}^2\) on \(U_{i,q}\). Hence, the flow map $F$ is continuous relative to $C$, and therefore $F$ is also outer-semicontinuous and locally bounded relative to $C$, with nonempty and convex values.

Next,~since $\mathcal Q_i$ is finite and every function $V_{i,q}$ is continuous, the set $\mathcal Q_i^\star(p)$ is nonempty for every $p$. Moreover,
$\mathcal Q_i^\star$ has a closed graph. Thus, the mapping $g$ is OSC and LB relative to $D$. 
%
%
%
Finally, by definition, $G$ also has a closed graph and it is locally bounded relative to
$D$ and has nonempty values. \hfill $\blacksquare$

\vspace{0.2cm}\noindent
\subsubsection{Proof of Item (b)} We show that  every solution of
$\mathcal H_1$ remains in $\mathcal W_{\underline s}\times\mathcal M$ for its entire hybrid domain. First, note that jumps leave the continuous state unchanged and therefore preserve $\mathcal W_{\underline s}$. When $(p,m)\in C_0\times\{0\}$, we have that
\begin{equation}\label{distancelowermode0}
    s_i(p)\geq\rho_i^{\rm on}>\underline s_i,~~~\forall~~i\in\mathcal{V},
\end{equation}
which does not intersect a safety boundary. 

Now, suppose obstacle $i$ is active, i.e., \(m=(i,q)\) for some \(q\in\mathcal Q_i\). At
$s_i(p)=\underline s_i$,~\eqref{eq:safety_derivative} gives $\dot s_i(p)\geq\gamma\eta_i>0$. Thus, the vector field points strictly into the safe workspace, which prevents $p(t)$ from leaving it. On the other hand, if $s_i(p)>\underline{s}_i$, we can consider two main cases:
\begin{enumerate}
\item If $p\in\mathcal O_i^{\rm off}$, then pairwise disjointness of the
expanded obstacle neighborhoods implies $s_\ell(p)>\rho_\ell^{\rm off}>\underline s_\ell$, for $\ell\neq i$. Hence no other safety boundary can be reached via flows or jumps while $m=(i,q)$. 
\item If $p\notin\mathcal O_i^{\rm off}$, the mode $m$ will jump  via ~\eqref{eq:deactivation_jump} such that $m^+=0$. From here, we have two possible cases:  
\begin{itemize}
\item If $p\in D_{0,\ell}$ for some $\ell$, then $(p,m)$ will jump again, this time via~\eqref{eq:activation_jump}, which leaves $p$ unchaged, and activates the obstacle $\ell$ via $m^+=(\ell,q)$. But, by the definition of $D_{0,\ell}$, this implies that $p^+\in\mathcal O_\ell^{\rm off}$, which is a case already covered above for both cases $s_\ell(p)=\underline{s_{\ell}}$ and $s_\ell(p)>\underline{s_{\ell}}$. 
\item If $p\in C_0$ and $m=0$, then we are back to the first case covered in the proof, where~\eqref{distancelowermode0} holds.
\end{itemize}
\end{enumerate}
Therefore, we conclude that \(F(x)\in T_C(x)\) for every \(x\in\partial C\setminus D\). Thus, solutions cannot leave the set $\mathcal{W}_{\underline{s}}\times\mathcal{M}$ via flows. Since jumps do not change the position and always map $m$ to $\mathcal{M}$, we obtain the forward invariance result. \hfill $\blacksquare$

\vspace{-0.3cm}
\subsection{Proof of Theorem 1: Items (c)-(d)}
\subsubsection{Auxiliary Results} To prove items (c)-(d), let us introduce the following auxiliary set
\begin{equation}\label{defsetK}
K:=C\cup\bigcup_{i=1}^{N}\bigcup_{q\in\mathcal Q_i}
\bigl(D_{i,q}^{\rm syn}\times\{(i,q)\}\bigr).
\end{equation}
Note that $K$ is not compact and it includes the flow set $C$. So, for all  $x(0,0)\in (C\cup D)\setminus K$, solutions to $\mathcal{H}_1$ can only evolve via jumps. Indeed,
\[
\begin{aligned}
(C\cup D)\setminus K
={}&
\bigl\{(p,0):p\in\mathcal W_{\underline s},\
s_i(p)<\rho_i^{\rm on}\text{ for some }i\bigr\}\\
&{}\cup
\bigcup_{i=1}^{N}\bigcup_{q\in\mathcal Q_i}
\bigl\{(p,(i,q)):p\in\mathcal W_{\underline s},\
s_i(p)>\rho_i^{\rm off}\bigr\}.
\end{aligned}
\]
The following lemma states some relevant properties of $K$.

\vspace{0.1cm}
\begin{lem}\label{propertiesofK}
The set $K$ is forward invariant and for every $x(0,0)\in (C\cup D)\backslash K$ there exists a solution \(x\) to $\mathcal{H}_1$, and for all such maximal solutions there exists \(j^\star\leq 2\) such that \((0,j^\star)\in\operatorname{dom}x\) and \(x(0,j^\star)\in K\). \hfill $\square$
\end{lem}

\vspace{0.1cm}
\textsl{Proof:} See Appendix~\ref{appendixA}. \hfill $\blacksquare$

\vspace{0.2cm} To facilitate the proofs of items (c)-(d), we will use an auxiliary hybrid system $\mathcal{H}_1(K):=\{C\cap K,F,D\cap K, G\cap K\}$, where the set $K$ is given by~\eqref{defsetK}. We will also consider the following Lyapunov function candidate
\begin{equation}
\label{eq:hybrid_lyapunov}
    \mathcal V(p,m)
    :=
    W_m(p)-f(p^\star).
\end{equation}
Note that, when $m=0$, we have
\begin{equation}
\label{eq:lyapunov_free_mode}
    \mathcal V(p,0)
    =
    f(p)-f(p^\star)
    \geq0.
\end{equation}
and when $m=(i,q)$, we have
\begin{align}
\mathcal V(p,(i,q))
&=
f(\Phi_{i,q}(p))-f(p^\star)
+
B_i(s_i(p))\geq0,
\label{eq:lyapunov_obstacle_mode}
\end{align}
because $\Phi_{i,q}(p)\in\mathcal W_{\underline s}$ and
$p^\star$ is the global minimizer of $f$. Thus, $\mathcal{V}(x)\geq0$ for all $x\in C\cup D$.

\vspace{0.1cm}
The following proposition is established via Lemmas~\ref{auxlema01},~\ref{lemmaauxflows}, and~\ref{lemmaauxjumps}, presented below.

\vspace{0.1cm}
\begin{prop}\label{aux_proposition1}
Consider the HDS $\mathcal{H}_1(K)$ and let $\mathcal{A}=\{p^\star\}\times\{0\}$. Let $\tilde{K}=\left(C\cup D\cup G(D\cap K)\right)\cap K$. There exist functions
$\alpha_1,\alpha_2\in\mathcal K_\infty$ such that $\mathcal{V}$ satisfies
\begin{subequations}
\begin{align}
\alpha_1(|x|_{\mathcal A})
    &\leq
    \mathcal V(x)
    \leq
    \alpha_2(|x|_{\mathcal A}),~~\forall~x\in\tilde{K}\\
   \langle \nabla\mathcal{V}(x),F(x)\rangle&\leq 0,~~\forall~x\in C\cap K,\\
   \mathcal{V}(\tilde{g})-\mathcal{V}(x)&\leq0,~~\forall~ \tilde{g}\in G(x),~\forall~x\in D\cap K
\end{align}
\end{subequations}

\end{prop}

\vspace{0.1cm}
\begin{lem}\label{auxlema01}
There exist functions
$\alpha_1,\alpha_2\in\mathcal K_\infty$ such that for all $x\in \tilde{K}$ we have $\alpha_1(|x|_{\mathcal A})
    \leq
    \mathcal V(x)
    \leq
    \alpha_2(|x|_{\mathcal A})$.  \hfill $\square$
%
\end{lem}

\textsl{Proof:} For all $x\in K$ we have
\begin{equation}
\label{eq:lyapunov_zero_set}
    \mathcal V(x)=0
    \quad\Longleftrightarrow\quad
    x\in\mathcal A.
\end{equation}
Indeed, if the equality in~\eqref{eq:lyapunov_zero_set} holds with $m=(i,q)$ for some $i\in\mathcal{V}$ and $q\in\mathcal{Q}_i$, then it must be the case that
$\Phi_{i,q}(p)=p^\star$. However, for all $x \in K$ we have $s_i(\Phi_{i,q}(p))=s_i(p)\leq\rho_i^{\rm off}$,
whereas Assumption~\ref{ass:obstacle_geometry} gives $s_i(p^\star)>
    \rho_i^{\rm off}$ for all $i\in\mathcal{V}$, which is a contradiction. Also, for $r\geq0$, define
\begin{equation}
\label{eq:lyapunov_sublevel}
    \Omega_r
    :=
    \left\{
        x\in C\cup D:
        \mathcal V(x)\leq r
    \right\}.
\end{equation}
When $m=0$,~\eqref{eq:lyapunov_sublevel} leads to the set
\begin{equation*}
    \Omega_r^0
    :=
    \left\{
        (p,0)\in \left(\bigcup_{i=1}^ND_{0,i}\cup C_0\right)\times\{0\}:
        f(p)-f(p^\star)\leq r
    \right\}
\end{equation*}
which is bounded by the coercivity of $f$, and it is closed because $C_0$ and $\bigcup_{i=1}^ND_{0,i}$ are closed sets. Hence $\Omega_r^0$ is compact.

\vspace{0.1cm}\noindent 
When $m=(i,q)$,~\eqref{eq:lyapunov_sublevel} leads to the set
\begin{equation*}
    \Omega_r^{i,q}
    :=
    \left\{
        (p,(i,q))\in C\cup D:
        \mathcal V(p,(i,q))\leq r
    \right\}.
\end{equation*}
To show that \(\Omega_r^{i,q}\) is bounded, we consider the cases \(s_i(p)\leq\rho_i^{\rm off}\) and \(s_i(p)>\rho_i^{\rm off}\). In the first case, \(\|p-p_i\|\leq d_i^\star+\rho_i^{\rm off}\). In the second case, the warp reduces to the identity and the barrier vanishes, so \(\mathcal V(p,(i,q))=f(p)-f(p^\star)\). Thus \(p\) belongs to the compact sublevel set \(\{p\in\mathcal W_{\underline s}:f(p)\leq f(p^\star)+r\}\). Since \(C\cup D\) is closed and \(\mathcal V\) is continuous on \(C\cup D\), \(\Omega_r^{i,q}\) is closed and therefore compact.

\vspace{0.1cm}\noindent
Finally, since the set $\mathcal{M}$ is finite, we have that
\begin{equation}
\label{eq:compact_sublevels}
    \Omega_r
    =
    \Omega_r^0
    \cup
    \bigcup_{i=1}^N
    \bigcup_{q\in\mathcal Q_i}
    \Omega_r^{i,q}
\end{equation}
is compact for every $r\geq0$. Thus, $\mathcal V$ is proper and positive definite with
respect to $\mathcal A$ on  $\left(C\cup D\cup G(D)\right)\cap K$. \hfill $\blacksquare$ 

\vspace{0.1cm}
\begin{lem}\label{lemmaauxflows}
During flows of system $\mathcal{H}_1(K)$, we have that
\begin{equation}
\langle \nabla\mathcal{V}(x),F(x)\rangle\leq 0,~~\forall~x\in C\cap K=C,
\end{equation}
where $F$ is given by~\eqref{eq:averaged_flow_map}. \hfill $\square$
\end{lem}

\textsl{Proof:} By direct computation, we obtain
\begin{align}
    \dot{\mathcal V}=
    \nabla W_m(p)^\top
    \left(-\gamma\nabla W_m(p)\right)=
    -\gamma
    \|\nabla W_m(p)\|^2
    \leq0,
\label{eq:lyapunov_flow_decrease}
\end{align}

\vspace{-0.2cm}\noindent 
for all $x\in C\cap K=C$. \hfill $\blacksquare$

\vspace{0.1cm}

\begin{lem}\label{lemmaauxjumps}
During jumps of system $\mathcal{H}_1(K)$, we have that:
\begin{enumerate}\renewcommand{\labelenumi}{(\alph{enumi})}
\item  For all $i\in\mathcal{V}$ and all $x\in K\cap \left(D_{0,i}\times\{0\}\right)\cup \left(D_{i,q}^{\rm off}\times\{(i,q)\}\right)$
\begin{equation}\label{jumpLyap1}
\mathcal{V}(\tilde{g})\leq\mathcal{V}(x),~~\forall \tilde{g}\in G(x).
\end{equation}
\item For all $i\in\mathcal{V}$ and all $x\in K\cap \left(D_{i,q}^{\rm syn}\times\{i,q\}\right)$
\begin{equation}\label{synergisticjumps}
\mathcal{V}(\tilde{g})-\mathcal{V}(x)\leq -\delta_i,~~\forall~\tilde{g}\in G(x).
\end{equation}
\end{enumerate}
\hfill$\square$
\end{lem}

\vspace{0.1cm}
\textsl{Proof:} To establish~\eqref{jumpLyap1}, we study the two possible jump-triggering conditions:

\vspace{0.1cm}\noindent
1) If $x\in K\cap (D_{0,i}\times\{0\})$, then, by the definition of the sets $K$ and $D_{0,i}$, we must have that $p\in C_0\cap D_{0,i}$, which implies $s_i(p)=\rho_i^{on}>\rho_i^{w}$. By~\eqref{eq:barrier_properties} and~\eqref{eq:warp_regions}, we obtain $\Phi_{i,q}(p)=p$ and $B_i(s_i(p))=0$ for all $q\in\mathcal{Q}_i$, and therefore
\begin{align}
\label{eq:activation_zero_change}
    \mathcal V(x^+)-\mathcal V(x)&= \Big(f\bigl(\Phi_{i,q^+}(p^+)\bigr)+B_i(s_i(p^+))-f(p^\star)\Big)\notag\\
    &~~~-\Big(f(p)-f(p^\star)\Big)\notag\\
    &=f(p)-f(p^{\star})-\big(f(p)-f(p^\star)\big)=0.
\end{align}
On the other hand, if $x\in K\cap (D_{i,q}^{\rm off}\times\{(i,q)\})$, then $p\in \left(C_{i,q}\cup D_{i,q}^{\rm syn}\right)\cap D_{i,q}^{\rm off}$, which implies that $s_i(p)=\rho_i^{\rm off}>\rho_i$. In this case, using~\eqref{eq:lyapunov_free_mode}, we obtain
\begin{equation}\label{eq:deactivation_zero_change}
\mathcal{V}(x^+)-\mathcal{V}(x)=(f(p)-f(p^{\star}))-(f(p)-f(p^{\star}))=0.
\end{equation}
%


%

\vspace{0.1cm}\noindent 
2) If $x\in K\cap \left(D_{i,q}^{\rm syn}\times\{(i,q)\}\right)$, then~\eqref{eq:activation_jump} keeps \(p\) fixed and changes the mode from \((i,q)\) to \((i,q^+)\), where \(q^+\in\arg\min_{\bar q\in\mathcal Q_i}V_{i,\bar q}(p)\). By definition, the synergy gap is the difference between the current potential and the smallest available potential at that same position. Thus
\begin{align}\label{synergisticdecrease01}
\mathcal{V}(x^+)-\mathcal{V}(x)&=\min_{\bar q\in\mathcal Q_i}V_{i,\bar q}(p)-V_{i,q}(p)\notag\\
&=-\mu_i(p,q)\leq -\delta_i
\end{align}
where the last inequality follows because the set \(D_{i,q}^{\rm syn}\) enables this jump only when the pre-jump gap satisfies \(\mu_i(p,q)\geq\delta_i\). 

The result of the lemma follows by combining~\eqref{eq:activation_zero_change},~\eqref{eq:deactivation_zero_change}, and~\eqref{synergisticdecrease01}.  \hfill $\blacksquare$

\vspace{0.2cm}
The following two lemmas will also be instrumental for our analysis.

\vspace{0.1cm}
\begin{lem}\label{auxnumbersynjumps}
There exists $N^*\in\mathbb{Z}_{\geq}$ such that for every solution $x$ to $\mathcal{H}_1(K)$, the maximum number of jumps triggered by the condition $x\in D_{i,q}^{\rm syn}\times{(i,q)}$ is bounded by $N^*$. \hfill $\square$
\end{lem}

\textsl{Proof:} Let $ \delta_{\min}:=\min_{i=1,\ldots,N}\delta_i>0$. Since, by Proposition~\ref{aux_proposition1}, $\mathcal V$ does not increase during flows or jumps of $\mathcal{H}_1(K)$, and since by Lemma~\ref{lemmaauxjumps}-(b) every synergistic jump decreases $\mathcal V$ by at least
$\delta_{\min}$, the maximum number of jumps of the form~\eqref{eq:activation_jump} that can occur must satisfy $N^*
    \leq
    \left\lfloor
        \frac{\mathcal V(x(0,0))}
             {\delta_{\min}}
    \right\rfloor$. \hfill $\blacksquare$

\vspace{0.2cm}
\begin{lem}\label{lemmaVdot}
Let $\mathcal{A}=\{p^\star\}\times\{0\}$, and $\mathcal{V}$ be given by~\eqref{eq:hybrid_lyapunov}. Then, $  \left\{
        x\in C:
        \langle \nabla\mathcal V(x),F(x)\rangle=0
    \right\}
    =
    \mathcal A$. \hfill $\square$
%
%
\end{lem}

\textsl{Proof:} By the definition of $W_0$ in~\eqref{eq:mode_potential}, when $m=0$ we have that $\nabla W_0(p)=0
    \quad\Longleftrightarrow
    p=p^\star\in C_0$, where the inclusion follows by Assumption~\ref{ass:obstacle_geometry} and the definition of $C_0$. Now, let $m=(i,q)$. By Lemma~\ref{criticalpointsV}, every critical point of
$V_{i,q}$ is of the form $p=p_{q,c}$, with $c\in\mathcal C_i$. By Lemma~\ref{lemma:synergisticgap}, at such a point, $\mu_i(p_{q,c},q)\geq\Delta_i>\delta_i$. Therefore
\[
    p_{q,c}\notin C_{i,q}~~\text{and}~~
    p_{q,c}\in D_{i,q}^{\rm syn}.
\]
Consequently, by the definition of the flow set~\eqref{eq:global_flow_set}, we necessarily have that in the flow set $\dot{\mathcal{V}}$ vanishes only at $p=p^\star$, $m=0$, which is precisely $\mathcal{A}$. \hfill $\blacksquare$

\vspace{0.2cm}
\subsubsection{Proof of Item (c)} First, we establish the existence and completeness of solutions properties for the HDS $\mathcal{H}_1(K)$.

\vspace{0.1cm}
\begin{lem}\label{lemma:auxh1kcomplete}
Consider the HDS $\mathcal{H}_1(K)$. Then, for every initial condition there exist a solution, and all such maximal solutions are complete. \hfill $\square$
\end{lem}

\vspace{0.1cm}
\textsl{Proof:} In the interior of the flow set $C$, existence of solutions follows directly by the continuity property of the flow map $F$. At the boundary of $C_0$, we have that $\partial C_0\subset
    \bigcup_{i=1}^N D_{0i}$. Hence, whenever a flowing solution in the set $C_0$ reaches a boundary through which continued flow is impossible, a jump is enabled. 
     On the other hand, whenever the system flows in the set $C_{i,q}$, its boundary satisfies $\partial C_{i,q}
    \setminus
    \partial\mathcal W_{\underline s}
    \subset
    D_{i,q}^{\rm syn}
    \cup
    D_{i,q}^{\rm off}$, which also allows continuation of solutions via jumps. At the safety boundary $s_i(p)=\underline s_i$, the strict
inward-pointing condition
\eqref{eq:safety_derivative} guarantees viability of the flows. It follows that solutions exist via flows from all points in $C\cap K=C$. 

Next, we show that the jump map of $\mathcal{H}_1(K)$ always maps back to $(C\cup D)\cap K$. In particular, there are three scenarios:

\vspace{0.1cm}\noindent
1) By the definition of the sets $K$ and $D_{0,i}$, we have that
\begin{equation}\label{implicationactivation}
x\in (D_{0,i}\times\{0\})\cap K\implies s_i(p)=\rho_i^{\rm on}<\rho_i^{\rm off},
\end{equation}
%
which implies $\Phi_{i,q}(p)=p$ and $B_i(s_i(p))=0$. By the definition of $\mu$ in~\eqref{eq:synergy_gap}, this implies that $\mu_i(p,q)=0$ for all $q$, and after the jump via~\eqref{eq:activation_jump} solutions land in $C_{i,q}\times\{(i,q)\}$.

\vspace{0.2cm}\noindent
2) If $x\in (D_{i,q}^{\rm syn}\times\{(i,q)\})\cap K$, then $p^+=p,~q^+\in\mathcal Q_i^\star(p)
$, which implies $\mu_i(p^+,q^+)=0$. So, the post-jump state satisfies \(x^+\in C_{i,q^+}\times\{(i,q^+)\}\subset C\).

\vspace{0.2cm}\noindent
3) By the definition of the sets $K$ and $D_{i,q}^{\rm off}$, we have that
\begin{align}
x\in K\cap (D_{i,q}^{\rm off}\times\{(i,q)\})&\implies  p\in \left(C_{i,q}\cup D_{i,q}^{\rm syn}\right)\cap D_{i,q}^{\rm off}\notag\\
&\implies s_i(p)=\rho_i^{\rm off}
\end{align}
Since  $\rho_i^{\rm off}>\rho_i^{\rm on}$, pairwise disjointness of the sets $\{\mathcal{O}_j^{\rm off}\}_{j=1}^{\mathcal{V}}$ gives
\[
    s_\ell(p)>
    \rho_\ell^{\rm off}>
    \rho_\ell^{\rm on},
    \qquad
    \ell\neq i.
\]
Hence the jump map~\eqref{eq:deactivation_jump} lands in $C_0\times\{0\}$.

Since, by Proposition~\ref{aux_proposition1}, $\mathcal V$ is nonincreasing, every solution starting from
$x_0\in (C\cup D) \cap K$ remains in the compact set $  \Omega_{\mathcal V(x_0)}$, ruling out finite escape times. Thus, restricted to $K$, for every initial condition there exist a solution, and all such maximal solutions are complete. \hfill $\blacksquare$

\vspace{0.1cm}
Equipped with Lemma~\ref{lemma:auxh1kcomplete}, we now establish the existence and
completeness of solutions properties for system $\mathcal{H}_1$. Indeed, by Lemma~\ref{propertiesofK}, for all initial conditions $x(0,0)\in (C\cup D)\backslash K$ there exists a solution $x$ to $\mathcal{H}_1$, and all such maximal solutions will enter $K$ after at most 2 jumps. By Lemma~\ref{lemma:auxh1kcomplete}, once solutions enter $K$, they are all complete. This observation establishes the existence and completeness of solutions property for $\mathcal{H}_1$.

Absence of Zeno behavior follows by also combining Lemma~\ref{lemma:auxh1kcomplete} and the following lemma.
\begin{lem}\label{nonZenoproperty}
Every solution of $\mathcal{H}_{1}(K)$ is uniformly non-Zeno. \hfill $\square$
\end{lem}

\textsl{Proof:} Let $h_i:=
    \rho_i^{\rm off}-\rho_i^{\rm on}
    >0$.
%
%
For $r\geq0$, compactness of the set $\Omega_r$, defined in~\eqref{eq:lyapunov_sublevel}, and local boundedness of
$F$, imply the existence of
\begin{equation}
\label{eq:speed_bound}
    M_r
    :=
    \max_{x\in C\cap\Omega_r}
    \|F(x)\|
    <\infty.
\end{equation}
If $M_r>0$, successive jumps triggered by the sets $D_{0,i}$ and $D_{i,q}^{\rm off}$ with the same obstacle $i$ require at least  $\frac{h_i}{M_r}$ units of continuous time.  Also, since the sets $\{\mathcal{O}_j^{\rm off}\}_{j=1}^{\mathcal{V}}$ are pairwise disjoint, we have that $d_{\rm sep}:=\min_{i\neq\ell}\operatorname{dist}
    \left(\mathcal O_i^{\rm off},\mathcal O_\ell^{\rm off}\right)>0.$
Therefore, transitions between different obstacles require at
least $\frac{d_{\rm sep}}{M_r}$ units of continuous time whenever $M_r>0$. Moreover, no infinite sequence of jumps can occur from a given initial condition in the jump set. In particular, as shown in the proof of Lemma~\ref{lemma:auxh1kcomplete}, when $x\in (D_{0,i}\times\{0\})\cap K$, condition~\eqref{implicationactivation} holds, which implies that
%
no jumps are immediately enabled. When $x\in D_{i,q}^{\rm syn}\times\{(i,q)\}$, jumps land in a minimizing mode
with $\mu_i=0$. Moreover, a synergistic jump cannot occur at
$s_i(p)_=\rho_i^{\rm off}$ because there all warps are the identity
and therefore $\mu_i=0<\delta_i$.  Finally, a jump triggered by the set $D_{i,q}^{\rm off}\times\{(i,q)\}$ lands in the mode $m=0$ with  $s_i(p)=\rho_i^{\rm off}>\rho_i^{\rm on}$ and outside all other expanded obstacle neighborhoods.

Together with the finite bound on synergistic jumps established in Lemma~\ref{auxnumbersynjumps}, these observations exclude Zeno
behavior, uniformly in $(C\cup D)\cap K$.

\vspace{0.2cm}
\subsubsection{Proof of Item (d)} 
%






We first establish the following auxiliary lemma:

\vspace{0.1cm}
\begin{lem}\label{lemmaUGASk}
Consider the HDS $\mathcal{H}_1(K)$. Then, there exists $\beta\in\mathcal{KL}$ such that for all solutions $x$ and all $x(0,0)\in (C\cup D)\cap K$ the following bound holds:
\begin{equation}\label{eq:ugas_KLproof}
    |x(t,j)|_{\mathcal A}
    \leq
    \beta_K\left(
        |x(0,0)|_{\mathcal A},
        t+j
    \right).
\end{equation}
for all $(t,j)\in\text{dom}(x)$. \hfill $\square$
\end{lem}

\textsl{Proof:} By Proposition~\ref{aux_proposition1}, the set $\mathcal{A}$ is uniformly globally stable (UGS) for $\mathcal{H}_1(K)$.
To establish uniform global attractivity (UGA), fix arbitrary constants $0<a<b<\infty$ and consider the set
\begin{equation}
\label{eq:lyapunov_annulus}
    K_{a,b}
    :=
    \left\{
        x\in C\cap K=C:
        a\leq\mathcal V(x)\leq b
    \right\}.
\end{equation}
Let $\Omega_b$ be defined as in~\eqref{eq:lyapunov_sublevel}, which is compact. Since $C$ is closed, the set $K_{a,b}$ is also
compact. Moreover, $K_{a,b}\cap\mathcal A=\varnothing$. By Lemma~\ref{lemmaVdot},
\[
    \|\nabla W_m(p)\|>0,~~~\forall~
    x\in K_{a,b}.
\]
Continuity and compactness therefore imply the existence of
$c_{a,b}>0$ such that $\|\nabla W_m(p)\|
    \geq
    c_{a,b}$, for all
    $x\in K_{a,b}$. Consequently, using~\eqref{eq:lyapunov_flow_decrease} whenever a solution flows while
$a\leq\mathcal V(x)\leq b$, we have that:
\begin{equation}
\label{eq:uniform_V_flow_decrease}
    \dot{\mathcal V}
    \leq
    -\gamma c_{a,b}^2
    <0.
\end{equation}
On the other hand, by Lemma~\ref{lemmaauxjumps}-(b), synergistic jumps decrease $\mathcal V$ by at least
$\delta_{\min}$ and can therefore occur only finitely many times on each sublevel set $\Omega_b$. By Lemma~\ref{lemmaauxjumps}-(a), the other jumps in the system do not increase the value of $\mathcal V$, and, by Lemma~\ref{nonZenoproperty},
there exists a uniform positive amount of continuous flow time between successive zero-decrease jumps on $\Omega_b$. 

It follows that there exists $T_{a,b}>0$ such that every solution satisfying $\mathcal V(x(0,0))\leq b$ also satisfies
\[
    x(t,j)\in \mathcal{L}_a:=\{y\in\mathcal (C\cup D) \cap K:\mathcal V(y)<a\}
\]
for all $(t,j)\in\text{dom}(x)$ with $t+j\geq T_{a,b}$, and remains in $\mathcal{L}_a$ there thereafter because $\mathcal V$ is nonincreasing. This implies that $\mathcal A$ is uniformly globally attractive for $\mathcal{H}_{1}(K)$.


The UGS and UGA properties imply that $\mathcal A$ is UGAS for $\mathcal{H}_1(K)$. Thus, there exists
$\beta\in\mathcal{KL}$ such that all solutions to $\mathcal{H}_1(K)$ satisfy~\eqref{eq:ugas_KLproof}.\hfill $\blacksquare$
%
%

\vspace{0.2cm}
Equipped with Lemma~\ref{lemmaUGASk}, we now establish UGAS of $\mathcal{A}$ for system $\mathcal{H}_1$. Since $K$ is not compact, we cannot directly use the hybrid reduction principle of~\cite[Ch, 7]{goebelHybridDynamical2012}. Therefore, we instead proceed to establish the $\mathcal{KL}$ bound directly by leveraging Lemma~\ref{propertiesofK}. First, using Lemma~\ref{lemmaUGASk}, every solution \(y\) to \(\mathcal H_K\) satisfies
\begin{equation}\label{KLboundrestricted}
|y(t,j)|_{\mathcal A}
\leq \beta_K\bigl(|y(0,0)|_{\mathcal A},t+j\bigr),~~\text{for all }(t,j)\in\operatorname{dom}y.
\end{equation}
Fix a maximal solution \(x\) of \(\mathcal H\) with \(x(0,0)\in C\cup D\). Using Lemma~\ref{propertiesofK}, let \(j^\star\in\{0,1,2\}\) be its first entry index into \(K\), so that \(x(0,j^\star)\in K\). 
Since, by Lemma~\ref{propertiesofK}, the set \(K\) is forward invariant, we have that the shifted signal
\[
y(t,k):=x(t,k+j_\star)
\]
is a solution of \(\mathcal H_K\) on the shifted domain. This solution is maximal for \(\mathcal H_K\), since any extension of it could be appended to the initial sequence to extend \(x\). Thus, completeness of maximal solutions on \(K\) also gives completeness of \(x\).

Let $M:=\max_{m\in\mathcal M}\|m\|$, $r:=|x(0,0)|_{\mathcal A}$. Since \(p^\star\in \text{int}(C_0)\), there exists a neighborhood of \(p^\star\) liying strinctly in \(C_0\).  Therefore, there exists $\varepsilon>0$ such that $|x(0,0)|_{\mathcal{A}}< \varepsilon$ implies that $x(0,0)\in K$.
We consider two cases:

(a) If \(r<\varepsilon\), then \(j^\star=0\) because the state is already in $K$. 

(b) If \(r\geq\varepsilon\), by Lemma~\ref{propertiesofK}, the system will experience at most two jumps before entering $K$, leaving \(p\) fixed, so that for \(0\leq j\leq j^\star\),
\begin{align*}
|x(0,j)|_{\mathcal A}&\leq \|p(0,0)-p^\star\|+M\leq r+M\\
&\leq \left(1+\frac{M}{\varepsilon}\right)r= \left(1+\frac{M}{\varepsilon}\right)|x(0,0)|_{\mathcal A}.
\end{align*}
Therefore, in both cases, for all $0\leq j\leq j^\star$
\begin{equation}\label{comparisonafterj}
|x(0,j)|_{\mathcal A}\leq\kappa(r),~~~
\kappa(r):=\left(1+\frac{M}{\varepsilon}\right)r.
\end{equation}
In particular, \(\kappa\in\mathcal K_\infty\).

Next, we combine the bound~\eqref{comparisonafterj} with the $\mathcal{KL}$ bound~\eqref{KLboundrestricted}. For every \((t,j)\in\operatorname{dom}x\) with \(j\geq j^\star\), we have that
\begin{equation}
|x(t,j)|_{\mathcal A}\leq \beta_K\bigl(|x(0,j_\star)|_{\mathcal A},t+j-j_\star\bigr)\leq \beta_K\bigl(\kappa(r),[t+j-2]_+\bigr),
\end{equation}
where \([a]_+:=\max\{a,0\}\). The last inequality uses \(j_\star\leq2\) (from Lemma~\ref{propertiesofK}) and monotonicity of \(\beta_K\) in its second argument. Before entry, \(t=0\) and \(j<j^\star\leq 2\), so the bound \(\kappa(r)\) applies. Therefore, a single \(\mathcal{KL}\) bound covering both portions is given by
\[
\beta(r,s)
:=
\beta_K\bigl(\kappa(r),[s-2]_+\bigr)
+\kappa(r)e^{\,2-s}.
\]
Indeed, for \(s\leq2\), the exponential factor is at least one, so the second term covers the entire initial sequence. The first term covers the tail. For each fixed \(s\), \(\beta(\cdot,s)\) is of class \(\mathcal K\). For each \(r>0\), \(\beta(r,\cdot)\) is strictly decreasing to zero, with strict decrease supplied by the exponential term even on \([0,2]\). Consequently,
\[
|x(t,j)|_{\mathcal A}
\leq \beta\bigl(|x(0,0)|_{\mathcal A},t+j\bigr).
\]
for all $(t,j)\in\operatorname{dom}x$. Since the same function \(\beta\in\mathcal{KL}\) works for every initial condition in \(C\cup D\) and solution to $\mathcal{H}_1$, we obtain UGAS of $\mathcal{A}$. \hfill $\blacksquare$
%

%
\subsection{Proof of Theorems 2 and 3}
The following lemma will be used in the proofs.
\vspace{0.1cm}
\begin{lem}\label{exactconvergence}
Consider the HDS $\mathcal{H}_2$ given by~\eqref{HDSH2}. Fix \(\varepsilon>0\), and let \(\gamma,\omega>0\). Then, the set
\begin{equation}\label{Aalternative}
\tilde{\mathcal{A}}=\{p^\star\}\times\{0\}\times\mathbb S^1
\end{equation}
is locally asymptotically stable. Moreover, there exists a compact forward-invariant neighborhood of \(\tilde{\mathcal{A}}\) on which every maximal solution is complete and converges to \(\tilde{\mathcal{A}}\). This neighborhood can be chosen independently of \(\varepsilon\). 
\hfill $\square$
\end{lem}

\vspace{0.1cm}\noindent 
\textbf{Proof:} Let $M_r:=\{p^{\star}\}+r\mathbb{B}$ and \(V(p)=W_0(p)-W_0(p^\star)\). Select $r>0$ sufficiently small such that: (a) $M_r\times\{0\}\subset C\setminus D$; (b) $V$ is \(\mathcal{C}^2\) on an open neighborhood of $M_r$; \(p^\star\) is a strict local minimizer of \(W_0\) and its only critical point in $M_r$; and (c) \(V(p)>0\) for all \(p\in M_r\setminus\{p^\star\}\). Such $r$ always exists due to the construction of the sets $C$ and $D$, and the assumptions of Theorem 2. Let $0<c<\min_{\|p-p^\star\|=r}V(p)$ and 
set
\begin{equation}\label{omegacdef}
\Omega_c=
\{p\in M_r:V(p)\le c\}
\times\{0\}\times\mathbb S^1, 
\end{equation}
which is compact.  Since \(\Omega_c\subset C_2\setminus D_2\), solutions starting there can only flow, with \(m=0\). Along these flows, we have
\[
\dot V(p)
=\nabla W_0(p)^\top
\bigl(-2\gamma\rho\rho^\top\nabla W_0(p)\bigr)
=-2\gamma\bigl(\rho^\top\nabla W_0(p)\bigr)^2,
\]
which is non-positive. Hence \(\Omega_c\) is forward invariant. Compactness and local Lipschitz continuity of the flow dynamics imply that every maximal solution starting in \(\Omega_c\) is complete, and the same construction works for every \(\varepsilon>0\).

To establish attractivity, consider a solution that stays in \(\{\dot V=0\}\cap\Omega_c\). Along this solution, we must have \(\rho^\top\nabla W_0(p)=0\), so \(\dot p=0\) and \(p(t)=\bar p\) for some constant \(\bar p\). Meanwhile, the heading satisfies $\varrho(t)=R_{\omega t/\varepsilon}\varrho(0)$. The heading therefore takes every direction in \(\mathbb S^1\) over one period. Thus, to have \(\rho(t)^\top\nabla W_0(\bar p)=0\) throughout that period we must have \(\nabla W_0(\bar p)=0\). By uniqueness of the critical point, \(\bar p=p^\star\). Thus the largest invariant subset of \(\{\dot V=0\}\cap\Omega_c\) is \(\mathcal A\). LaSalle’s invariance principle~\cite[Thm. 8.8]{goebelHybridDynamical2012} gives asymptotic stability of \(\mathcal A\) from every initial condition in \(\Omega_c\). \hfill $\blacksquare$


\vspace{0.1cm}\noindent 
\textbf{Proof of Theorem~\ref{thm:2}:} By item (a) in Theorem~\ref{thm:1}, the sets $C$ and $D$, and the set-value mapping $G$ satisfy their basic conditions. Also, by continuity of $\dot{p}$ and $\dot \varrho$ with respect to $\varrho$, and by item (a) in Theorem~\ref{thm:1}, the flow map~\eqref{flowmapH2} also satisfies the basic conditions. Since $\mathbb{S}^1$ is a closed set, it follows that $\mathcal{H}_2$ satisfies the hybrid basic conditions. 

Next, note that, since \(\varrho^\top \mathbb{R}_{\frac{\pi}{2}}\varrho=0\), we have \(\frac{d}{dt}\|\varrho\|^2=0\) during flows, so the heading remains on \(\mathbb S^1\). Moreover, for $\varepsilon>0$ sufficiently small, system~\eqref{HDSH2} is a singularly perturbed HDS that can be analyzed via averaging theory~\cite{wang2012analysis}. Since $
\frac{1}{2\pi}\int_0^{2\pi}2\varrho(\tau) \varrho(\tau)^\top\,d\tau=I_2$, averaging the dynamics $(\dot{p},\dot{m})$ in~\eqref{flowmapH2} we obtain
\begin{equation}
\dot{p}^{\rm ave}=-\gamma \nabla V_{m^{\rm ave}}(p^{\rm ave}),~~~\dot{m}^{\rm ave}=0,
\end{equation}
which implies that the average hybrid dynamics are precisely given by $\mathcal{H}_1$. By Theorem 1, this average system renders the set $\mathcal{A}$ UGAS. Then, by~\cite[Thm.2]{wang2012analysis}, the set $\mathcal{A}\times\mathbb{S}^1$ is semi-globally practically asymptotically stable as $\varepsilon\to0^+$ for $\mathcal{H}_2$. Thus, for any compact set of initial conditions and any $\nu>0$, there exists $\varepsilon^\star>0$ such that for each $\varepsilon\in(0,\varepsilon^{\star})$ the trajectories of the system will enter a $\nu$-neighborhood of the set $\tilde{\mathcal{A}}$, given by~\eqref{Aalternative}, in finite time. By Lemma~\ref{exactconvergence}, this set is locally asymptotically stable. Let $\nu>0$ sufficiently small such that $\tilde{\mathcal{A}}+\nu\mathbb{B}\subset \Omega_c$, where $\Omega_c$ is given by~\eqref{omegacdef}. Then, the finite-time convergence to $\mathcal{A}+\nu\mathbb{B}$ (uniform on compact sets of initial conditions) implies finite-time convergence to $\Omega_c$. By combining this property with the local asymptotic stability of $\tilde{\mathcal{A}}$ from initial conditions in $\Omega_c$, we obtain item (b).

\vspace{0.1cm}
Finally, item (c) follows by the closeness of solutions property~\cite[Thm. 1]{wang2012analysis} between the average dynamics and the original dynamics, which guarantees that the bound $|p(t,j)-p^{\rm ave}(t,j)|\leq \frac{\underline{s}_i}{2}$ holds on compact time domains and on compact sets of initial conditions. Since, by Theorem 1-(b) the set $\mathcal{W}_{\underline{s}}$ is forward invariant, the above closeness of solutions property, combined with the convergence of $p$ to the set $\Omega_c$ in finite time implied by item (b), and the fact that this set is in the interior of $C_0$, imply that all trajectories $p$ must remain in the set $\mathcal{W}_{\frac{\underline{s}}{2}}$ for all times in the domain of the solutions. \hfill $\blacksquare$

\vspace{0.1cm}\noindent 
\textbf{Proof of Lemma~\ref{lem:cap_error_bound}:}
Define
\[
    L_P :=
    \max_{m:\,K_{\rm cap}\cap C_m\neq\varnothing}
    \sup_{\hat p\in K_{\rm cap}\cap C_m}
    \|\nabla W_m(\hat p)\|.
\]
Each nonempty intersection $K_{\rm cap}\cap C_m$ is compact
because $K_{\rm cap}$ is compact and $C_m$ is closed.
Since $\nabla W_m$ is continuous on $C_m$ and the mode set
is finite, $L_P$ is finite. Along flows in mode $m$,
$\hat p\in K_{\rm cap}\cap C_m$. Hence, using the feedback
law $u_1$ and the fact that $\|\hat\varrho\|=\|\varrho\|=1$, we obtain $\|\dot p\|=|u_1|
    =2\gamma|\hat\varrho^\top\nabla W_m(\hat p)|
    \leq 2\gamma L_P$. Fix $(t,j)$ in the solution domain. For each
$\ell\in\{p,h\}$, let $t_\ell$ be the continuous time of
the most recent accepted correction of the corresponding
estimate up to $(t,j)$, or zero if no such correction has
occurred. The timer $s_\ell$ is zero at initialization and
immediately after each such correction. All other jumps
leave $s_\ell$ unchanged. Integrating
$\dot s_\ell\geq\underline\kappa_\ell$ therefore gives $t-t_\ell\leq
    \frac{s_\ell(t,j)}{\underline\kappa_\ell}$. Since the estimate $\hat p$ is constant from the last position
correction to $(t,j)$, and the true position is unchanged
at jumps, using the triangle inequality and the speed bound, we get
\begin{align*}
    \|e_p(t,j)\|
    \leq b_p+2\gamma L_P(t-t_p)
    &\leq b_p+\frac{2\gamma L_P}{\underline\kappa_p}s_p(t,j)\\
    &\leq b_p+\frac{2\gamma L_P T_p}{\underline\kappa_p}.
\end{align*}
Likewise, $\hat\varrho$ is constant from the last heading
correction to $(t,j)$, and the true heading is unchanged
at jumps. Since the true heading rotates at angular speed
$\omega/\varepsilon$, its angular displacement is bounded
by $(\omega/\varepsilon)(t-t_h)$. The triangle inequality
for the shortest angular distance on $\mathbb S^1$ gives
\begin{align*}
    \operatorname{dist}_{\mathbb S^1}
        \bigl(\hat\varrho(t,j),\varrho(t,j)\bigr)
    &\leq \min\!\left\{\pi,\,
        b_\psi+\frac{\omega}{\varepsilon}(t-t_h)\right\}\\
    &\leq \min\!\left\{\pi,\,
        b_\psi+\frac{\omega s_h(t,j)}
        {\varepsilon\underline\kappa_h}\right\}\\
    &\leq \min\!\left\{\pi,\,
        b_\psi+\frac{\omega T_h}
        {\varepsilon\underline\kappa_h}\right\}.
\end{align*}
The above two inequalities establish the result. \hfill $\blacksquare$

\vspace{0.1cm}\noindent 
\textbf{Proof of Theorem~\ref{theorem3}:}  Let $M:=\max_{m\in\mathcal M}\|m\|$, and $M_1:=\beta_1(\max_{z\in K}|z-p^*|+M,0)+2$, and $K_{\rm cap}:=\{p\}^*+M\mathbb{B}$. By Lemma~\ref{lem:cap_error_bound}, for all $(t,j)$ in all solutions of $\mathcal{H}_3$, the perception errors satisfy $|e_p(t,j)|\leq c_1$ and $|e_h(t,j)|\leq c_2$ where $c_1=b_p+\frac{2\gamma L_{K_{\rm cap}} T_p} {\underline{\kappa}_p}$, and $c_2=\min\{\pi,b_{\psi}+\frac{\omega T_h}{\varepsilon \underline{\kappa}_h}\}$, and where the norms are taken in the respective domains. Thus, since these constants can be made arbitrarily small by decreasing $(b_p,b_{\psi},T_p,T_h)$, it suffices to show that there exists $c_1,c_2>0$ sufficiently small such that the conclusion of Theorem~\ref{theorem3} holds. Indeed, this can be established as a Corollary of Theorem~\ref{thm:2}, and by observing that the $y$-dynamics of $\mathcal{H}_3$ can be written independently of those of $\hat{y}$ as follows

\vspace{0.1cm}\noindent 
For all $\tilde{y}:=(p+e_p,0,\varrho+e_h)\in C_2$:
\begin{subequations}\label{isolatedystem}
\begin{align}
\dot{y}&=\left(-2\gamma \varrho (\varrho+e_h)^\top\nabla V_m(p+e_p),0,\frac{\omega}{\varepsilon}R_{\frac{\pi}{2}}\varrho\right),
\end{align}
For all $\tilde{y}:=(p+e_p,0,\varrho+e_h)\in D_2$:
\begin{align}
y^+\in G_2(p+e_p,m,\varrho+e_h).
\end{align}
\end{subequations}
Fix $\varepsilon$ sufficiently small, and let $\chi:=\max\{c_1,c_2\}>0$, and consider the following inflated HDS obtained from the data of $\mathcal{H}_2:=(C_2,F_2,D_2,G_2)$:
\[
\mathcal H_\chi:~~
\begin{cases}
\dot x\in F_\chi, & x\in C_\chi,\\
x^+\in G_\chi, & x\in D_\chi,
\end{cases}
\]
where $C_\chi
=\{x\in\mathbb R^n:(x+\chi\mathbb B)\cap C_2\ne\varnothing\}$,
$F_\chi=\overline{\operatorname{co}}\,
F_2\bigl((x+\chi\mathbb B)\cap C_2\bigr)+\chi\mathbb B$,
$D_\rho=\{x\in\mathbb R^n:(x+\chi\mathbb B)\cap D_2\ne\varnothing\}$
$G_\chi=\bigcup_{g\in G_2((x+\chi\mathbb B)\cap D)}
\bigl(g+\chi\mathbb B\bigr)$. By construction, and using the bounds on $|e_p|$ and $|e_h|$, the data of $\mathcal{H}_{\chi}$ contains the data of the HDS~\eqref{isolatedystem}. Therefore, any stability property of the inflated system $\mathcal{H}_{\chi}$ is inherited by system~\eqref{isolatedystem}. 

To establish this stability property, note that, by Theorem~\ref{thm:2}, the nominal HDS $\mathcal{H}_2$ satisfies the hybrid basic conditions and renders the set $\mathcal{A}\times\mathbb{S}^1$ SGPAS as $\varepsilon\to0^+$. Thus, by~\cite{}, for each $\varepsilon>0$ sufficiently small, the same set is SGPAS as $\chi\to0^+$ for its inflated system $\mathcal{H}_{\chi}$. 

Combining the above observations, it follows that every solution $y$ of~\eqref{isolatedystem} satisfies the semi-global practical bound~\eqref{KLthm3}. In turn, this bound implies 
$$|p-p^*|\leq |x|_{\mathcal{A}}\leq \beta(|p-p^*|+M,0)+2$$
for all $(t,j)$ in the domain of the solutions. By the construction of $K_{\rm cap}$, and using the bound~\eqref{errorslemmabound}, we obtain that $p(t,j)+b_p\in \text{int}(K_{\rm cap})$ and the CAP mechanism does not interfere with the completeness of solutions of $\mathcal{H}_3$. \hfill $\blacksquare$
\section{CONCLUSION}
\label{sec:conclusion}
We introduce a hybrid controller for multi-obstacle avoidance and position stabilization in unicycles. The controller leverages a local angular warping of the space near the obstacles, and it is implemented using a perception mechanism that leverages vision-based control. The properties of stability, safety and regularity were certified for the controller. Numerical studies using a transformer-based vision detection mechanism validated the properties of the proposed controller. Future research directions will focus on 3D models and vehicles equipped with local sensors and perception mechanisms.

\bibliographystyle{ieeetr}
\bibliography{reference}
\section*{APPENDIX}
\subsection{Proof of Lemma~\ref{propertiesofK}}\label{appendixA}
\subsubsection{Existence of Solutions and Uniform Global Attractivity in Fixed Time} 
The sets \(C_{i,q}\) and \(D_{i,q}^{\rm syn}\) use the same position constraints and the complementary inequalities \(\mu_i(p,q)\leq\delta_i\) and \(\mu_i(p,q)\geq\delta_i\). Consequently,
\[
C_{i,q}\cup D_{i,q}^{\rm syn}
=
\{p\in\mathcal W_{\underline s}:s_i(p)\leq\rho_i^{\rm off}\}.
\]
If \(x(0,0)\in K\), we can take \(j^\star=0\). Otherwise, for all initial conditions $x(0,0)\in \left(C\cup D\right)\backslash K$, there are only two possible behaviors:

\vspace{0.1cm}\noindent 
\textsl{1)} If $m=0$ and $p$ is such that $s_i(p)<\rho_i^{\rm on}$ (i.e., $p\in \text{int}(D_{0,i})$), then the system will jump via~\eqref{eq:activation_jump}, and the post jump state will satisfy $p^+=p$, $m^+=(i,q)$ with $q\in\mathcal{Q}^{\star}_i(p)$. This implies that after the jump we have $\mu(p,q)=0$. Also, \(p\in\mathcal W_{\underline s}\) and \(s_i(p)\leq\rho_i^{\rm on}<\rho_i^{\rm off}\). Hence \(p\in C_{i,q^\star}\), so \(x(0,1)\in C\subset K\).

\vspace{0.1cm}\noindent 
\textsl{2)} If $m=(i,q)$ and $p$ is such that $s_i(p)>\rho_i^{\rm off}$, then $p$ is not near the obstacle $i$, but the current active mode is $m=(i,q)$. In this scenario, the system will jump via~\eqref{eq:deactivation_jump} such that $p^+=p$ and $m^+=0$. From here, there are two possibilities: a) the position $p$ was originally far from all other obstacles, i.e., $p\in C_0$, which implies $x(0,1)\in K$; b) otherwise, there exists an obstacle \(\ell\) with \(s_\ell(p)<\rho_\ell^{\rm on}\), so \(p\in D_{0\ell}\). The state \((p,0)\) lies outside \(C\), and maximality again forces a jump, this time via~\eqref{eq:activation_jump}, at \(t=0\). By the argument in case 1, \(x(0,2)\in C\subset K\).
Thus every maximal solution enters \(K\) after at most two jumps, both at \(t=0\) if two are needed. \(\square\)

\vspace{0.1cm}
\subsubsection{Forward Invariance}
Since \(C\) is closed, every positive-duration flow segment, including its endpoints, lies in \(C\subset K\). At jumps, we show that \(G(K\cap D)\subset C\subset K\). There are three possible cases:

\vspace{0.1cm}\noindent 
 \textsl{1)} If $x\in (D_{0,i}\times\{0\})\cap K$ for some $i\in\mathcal{V}$, then \(p\in C_0\cap D_{0i}\), so \(s_i(p)=\rho_i^{\rm on}<\rho_i^{\rm off}\). Thus, every allowed post-jump mode \((i,q^\star)\) satisfies \(\mu_i(p,q^\star)=0\), so the post-jump state lies in \(C\).

\vspace{0.1cm}\noindent
\textsl{2)} If $x\in (D_{i,q}^{\rm syn}\times\{(i,q)\})\cap K$, the jumps will not change $p$, which satisfies \(p\in\mathcal W_{\underline s}\) and \(s_i(p)\leq\rho_i^{\rm off}\). Since new mode satisfies \(\mu_i(p,q^+)=0\), the post-jump state lies in \(C\).

\vspace{0.1cm}\noindent 
\textsl{3)} If $x\in (D_{i,q}^{\rm off}\times\{(i,q)\})\cap K$, then \(s_i(p)=\rho_i^{\rm off}>\rho_i^{\rm on}\). Since \(p\in\mathcal O_i^{\rm off}\) and the expanded obstacle neighborhoods are pairwise disjoint, \(s_\ell(p)>\rho_\ell^{\rm off}>\rho_\ell^{\rm on}\) for every \(\ell\ne i\). Therefore \(p\in C_0\), and the post-jump state \((p,0)\) lies in \(C\).
Since no solution can leave $K$ via flow or jumps, we conclude (strong) forward invariance of $K$. \hfill $\blacksquare$

\vspace{0.1cm}\noindent 
\textbf{Proof of Proposition~\ref{prop:pseudoconvex_angular_descent}:} Fix $i$ and $c\in\mathcal C_i$. Since $s_i(c)<\rho_i$, we have that $ \|c-p_i\| <d_i^\star+\rho_i$. On the other hand,
$p^\star\notin\mathcal O_i^{\rm off}$ implies $\|p^\star-p_i\|
    >
    d_i^\star+\rho_i^{\rm off}$. Also, since $\rho_i<\rho_i^{\rm off}$, we have that $\|p^\star-p_i\|>\|c-p_i\|$. The critical-point condition in~\eqref{eq:obstacle_critical_set} ($\nabla P_i=0$) gives
\begin{equation}
\label{eq:critical_gradient_relation}
    \nabla f(c)
    =
    -B_i'(s_i(c))
    \nabla s_i(c).
\end{equation}
Since $s_i(c)<\rho_i$, by~\eqref{eq:barrier_properties}, we have:
\[
    -B_i'(s_i(c))
    =
    4k_i(\rho_i-s_i(c))^3
    >0.
\]
Thus, $\nabla f(c)$ points in the outward radial direction. Since $p^\star$ is the unique global minimizer, it satisfies $f(p^\star)<f(c)$. Pseudoconvexity therefore implies $\nabla f(c)^\top(p^\star-c)<0$, and hence $\nabla s_i(c)^\top(p^\star-c)<0$. Let
\[
h(t):=s_i(z(t))=\|z(t)-p_i\|-d_i^\star,
\qquad z(t)=c+t(p^\star-c).
\]
By the chain rule, (87) gives
\[
h'(0)=\nabla s_i(c)^\top(p^\star-c)<0.
\]
So for all sufficiently small \(t>0\), \(h(t)<h(0)\). This means \(z(t)\) is closer to \(p_i\) than \(c\) is, so it lies inside the circle through \(c\). On the other hand, at the other endpoint, \(z(1)=p^\star\), and (85) gives \(h(1)>h(0)\), so \(z(1)\) lies outside the circle. Let \(t_0>0\) be sufficiently small, such that \(h(t_0)<h(0)\). By continuity, there is a \(t_c\in(t_0,1)\) with \(h(t_c)=h(0)\). Cancelling \(d_i^\star\), gives:
%
\begin{equation}
\label{eq:second_circle_intersection}
    \|z(t_c)-p_i\|
    =
    \|c-p_i\|,
\end{equation}
which implies that $z(t_c)$ and $c$ have the same radial distance to $p_i$. Since differentiable pseudoconvex functions are semistrictly
quasiconvex\footnote{A function \(f\) on a convex domain is semistrictly quasiconvex if, whenever \(f(x)\ne f(y)\), we have $f\bigl((1-t)x+ty\bigr)<\max\{f(x),f(y)$ for every $t\in(0,1)$.}, and since $f(p^\star)<f(c)$, we have that $f(z(t))<f(c)$, for all $t\in(0,1)$. In particular, $f(z(t_c))<f(c)$. Since, by~\eqref{eq:second_circle_intersection}, $z(t_c)$ and $c$ lie on the same obstacle-centered circle, there exists a rotation angle $\lambda_{i,c}\in\mathbb S^1$ such that $z(t_c)=p_i+R_{\lambda_{i,c}}(c-p_i)$. Therefore,
\[
    f\left(
        p_i+R_{\lambda_{i,c}}(c-p_i)
    \right)
    <
    f(c),
\]
which establishes the condition of Assumption~\ref{ass:angular_descent}. \hfill $\blacksquare$

\end{document}